\documentclass[a4paper,11pt]{article}
\usepackage[utf8]{inputenc}
\usepackage[T2A]{fontenc}
\usepackage[english]{babel}
\usepackage[margin=1.25in]{geometry}
\usepackage{amsmath,amssymb,amsthm,enumitem,setspace,csquotes,graphicx,multicol,afterpage,longtable}

\usepackage[margin=10pt,font=small,labelfont=bf,labelsep=period]{caption} 
\usepackage[small,bf]{titlesec}
\titlelabel{\thetitle.\hspace{0.5em}}
\usepackage[colorlinks,allcolors=black]{hyperref}

\usepackage[style=numeric-comp,giveninits=true,language=auto,autolang=other,maxbibnames=100,mincrossrefs=100,sorting=nyt]{biblatex}
\renewrobustcmd*{\bibinitdelim}{\,}
\renewbibmacro*{in:}{}

\renewcommand{\P}{\mathrm{P}}
\newcommand{\Pt}{\mathrm{\widetilde P}}
\newcommand{\E}{\mathrm{E}}
\newcommand{\Et}{\mathrm{\widetilde E}}
\renewcommand{\S}{\mathcal{S}}
\newcommand{\M}{\mathcal{M}}
\renewcommand{\S}{\mathcal{S}}

\newcommand{\I}{\mathrm{I}}

\newcommand{\F}{\mathcal{F}}

\newcommand{\R}{\mathbb{R}}
\renewcommand{\hat}{\widehat}
\renewcommand{\epsilon}{\varepsilon}

\DeclareMathOperator*{\esssup}{ess\,sup}
\renewcommand{\H}{\mathrm{He}}

\newtheorem{theorem}{Theorem}

\newtheorem{proposition}{Proposition}
\newtheorem{lemma}{Lemma}
\theoremstyle{definition}

\newtheorem{remark}{Remark}

\title{Sequential changepoint detection for fractional\\Brownian motion under an interval criterion}
\author{A.\,A.\ Muravlev%
\thanks{Steklov Mathematical Institute of Russian Academy of Sciences, Moscow, Russia. Faculty of Computer Sciences, HSE University, Moscow, Russia.}
\and
A.\,N.\ Shiryaev%
\thanks{Steklov Mathematical Institute of Russian Academy of Sciences, Moscow, Russia.}
\and
M.\,V.\ Zhitlukhin\thanks{Steklov Mathematical Institute of Russian Academy of Sciences, Moscow, Russia. Faculty of Computer Sciences, HSE University, Moscow, Russia. Corresponding author. Email: mikhailzh@mi-ras.ru.}}
\date{}

\begin{document}
\onehalfspacing
\maketitle

\begin{abstract}
We consider the Bayesian problem of sequentially detecting the time at which a drift appears in a fractional Brownian motion.
The goal is to find a stopping time $\tau$ that maximizes the probability that the interval $[\tau-h,\tau+h]$ covers the changepoint for a fixed parameter $h$.
We reduce this problem to an optimal stopping problem for the likelihood ratio moving average process, then show that its discretized version can be solved numerically using a deep learning approach and obtain an estimate of the discretization error.

\end{abstract}

\section{Introduction}

A \emph{changepoint} of a stochastic process (also called a \emph{disorder time}) is an unobservable moment of time at which its characteristics change. 
The problem of sequential changepoint detection consists in identifying the changepoint from the observation of the process as soon as possible after it occurs.
Changepoint detection problems for standard Brownian motion and other diffusion processes have been extensively studied in the literature in various settings (see, e.g., \cite{Shiryaev17-en,PoorHadjiliadis08,TartakovskyNikiforov+14}).
One of the classical variants of a changepoint detection problem is to detect the time of appearance of a drift in a Brownian motion (see \cite{Shiryaev63-en}).

In this paper, we consider a changepoint detection problem for the drift of a \emph{fractional} Brownian motion.
Recall that it is a Gaussian process that generalizes standard Brownian motion and has correlated increments.
It is widely used for modeling in mathematical finance, telecommunications, hydrology, and other fields (see \cite{MandelbrotVanNess68,Beran94,Willinger+95,Hurst51}).
Analogues of the classical changepoint detection problems in the case of fractional Brownian motion remain unsolved in general.
The difficulties arise from the fact that fractional Brownian motion is neither a Markov process nor a semimartingale, which prevents the direct application of standard methods of stochastic analysis and optimal stopping theory.

Most of the literature on changepoint detection for fractional Brownian motion deals with \emph{offline} procedures, in which the full trajectory is observed (see, e.g., \cite{MishraRao14,Kucharczyk18,Kuan98,Bibinger20}).
Results on sequential, or \emph{online}, detection are scarce.
In \cite{ChronopoulouFellouris13}, the optimality of the CUSUM rule is established for Lorden's criterion under a special form of drift.
In \cite{GapeevStoyev17}, a changepoint detection problem for fractional Brownian motion is reduced to an optimal stopping problem, which is shown to have a solution.

The aim of the present paper is to show that a sequential changepoint detection problem for fractional Brownian motion can be solved numerically using deep learning methods.
We consider the following model of the observable process:
\[
X_t = \mu(t-\theta)^+ + B_t^H, \qquad t\ge 0,
\]
where $\mu> 0$ is a constant drift coefficient, $\theta\ge 0$ is the changepoint, and $B^H$ is a fractional Brownian motion with Hurst parameter $H\in (0,1)$.
We work within a Bayesian setting and assume that $\theta$ is an unobservable random variable with a uniform prior distribution, independent of $B^H$.
Changepoint detection rules are identified with stopping times $\tau$ of the filtration generated by the process $X$.
The goal is to find a detection rule $\tau$ which is as close to $\theta$ as possible (in the sense specified below).

Our approach is based on two main ideas.
First, we use an optimality criterion based on maximizing the probability of covering the changepoint by an interval of fixed length.
Namely, for a given $h>0$, we maximize $\P(|\tau-\theta| \le h)$. 
Not only does this criterion have a natural interpretation, but it also leads to a simpler numerical problem compared to classical criteria.
Second, instead of working with fractional Brownian motion directly, we show that the original changepoint detection problem can be reduced to a changepoint detection problem for a standard Brownian motion, but with a non-linear post-changepoint drift, and the latter problem can be further reduced to an optimal stopping problem without unobservable variables. 
The resulting problem is discretized and solved by using a deep learning method, which approximates the optimal stopping time by a neural network.
To control the accuracy of the solution, we solve, also numerically, the dual problem, which provides an upper bound for the value of the problem.
We show that the bounds are close to each other in a wide range of parameters of the model.
We also estimate the discretization error and prove that it is of order $N^{-(\frac12 \wedge(1-H))}$, where $N$ is the number of discretization steps.

The deep learning method thus yields detection rules that are close to optimal.
However, their structure is not transparent and admits no simple description.
For this reason, in the last part of the paper we construct simple threshold rules, which stop the observation when the moving average of the likelihood ratio process (our main statistic) exceeds a fixed threshold.
We show numerically that these rules perform only slightly worse than the deep learning rules in all tested configurations of the problem.

The paper is organized as follows.
In Section~\ref{sec:problem}, we state the changepoint detection problem.
In Section~\ref{sec:transform}, we describe the transformations that reduce it to an optimal stopping problem for standard Brownian motion.
Section~\ref{sec:discrete} is devoted to discretization of the problem and estimation of the discretization error.
In Section~\ref{sec:numerical}, we describe the numerical method for solving the discrete problem.
Section~\ref{sec:threshold} discusses threshold stopping rules.

\section{Formulation of the changepoint detection problem}
\label{sec:problem}

Let $B^H=(B_t^H)_{t\ge0}$ be a fractional Brownian motion with Hurst parameter $H\in(0,1)$ defined on a probability space $(\Omega,\F,\P)$, that is, a continuous Gaussian process with $B^H_0=0$, zero mean and covariance function
\[
\E(B_t^HB_s^H) = \frac12 (t^{2H} + s^{2H} - |t-s|^{2H}).
\]
The parameter $H$ characterizes the dependence of increments and the regularity of trajectories.
In the case $H=1/2$, the process $B^H$ is a standard Brownian motion.
If $H>\frac12$, the increments of $B^H$ are positively correlated, whereas if $H<\frac12$, they are negatively correlated.
Almost all trajectories of $B^H$ are H\"older continuous with exponent $\alpha$ for any $\alpha<H$.

Suppose that the observable process is
\begin{equation}
\label{changepoint-process}
X_t = \mu(t- \theta)^+ + B_t^H,
\end{equation}
where $\theta$ is the unknown time at which a drift appears.
We call $\theta$ a \emph{changepoint}.
The parameter $\mu>0$ is non-random and known.

We consider the \emph{Bayesian setting} of the changepoint detection problem, in which $\theta$ is a random variable with a known prior distribution and is independent of $B^H$. 
We assume that $\theta$ has the uniform distribution on the interval $[0,T]$ for a given $T>0$.
This leads to a computationally convenient formulation for the optimality criterion chosen below.

\emph{Changepoint detection rules} are identified with stopping times $\tau\le T$ of the filtration $\F^X_t = \sigma(X_s, s\le t)$, $t\in[0,T]$, generated by the observable process and completed.
By $\S$ we denote the set of all such stopping times.
Requiring $\tau$ to be a stopping time means that we are interested in \emph{online} detection procedures, where the trajectory of $X$ is observed sequentially (in contrast to \emph{offline} detection, where the full trajectory is visible from the beginning).

For a fixed $h\in(0,T/2)$, we call a detection rule $\tau^*\in\S$ \emph{$h$-optimal} if it attains the supremum
\begin{equation}
\label{disorder-problem}
\sup_{\tau\in\S} \P(|\theta-\tau| \le h).
\end{equation}
The problem of finding an $h$-optimal detection rule thus consists in constructing an interval $[\tau-h,\tau+h]$ which covers the changepoint with the maximal probability.
The goal of the paper is to provide a numerical procedure to find such an interval.

\begin{remark}[on the optimality criterion]
Bayesian changepoint detection problems for standard Brownian motion have been studied since the 1960s, and analytical solutions have been obtained for various optimality criteria; see, for example, \cite{Shiryaev61-en, ZhitlukhinShiryaev12-en}.
These results rely heavily on the specific form of the criterion under which the problem reduces to a Markov optimal stopping problem.

Criterion \eqref{disorder-problem} has scarcely been considered in the literature, since it does not allow such a reduction.
To the best of our knowledge, the solution obtained in the present paper is new even in the case of standard Brownian motion, $H=1/2$.
We note, however, that the limiting regime $h\to0$ was studied in our earlier note \cite{ZhitlukhinMuravlev+16}, and the interval criterion for discrete-time changepoint detection problems was considered by Bojdecki and Hosza in \cite{BojdeckiHosza84}, and by Szajowski and co-authors (see Chapter 4 of \cite{SofronovSzajowski24} and the references therein). 

At the same time, for fractional Brownian motion, criterion \eqref{disorder-problem} turns out to be more convenient than the classical criteria, as explained below in Remark~\ref{r:markov-problem}.
\end{remark}

\section{Reduction to an optimal stopping problem}
\label{sec:transform}

The aim of this section is to reduce the changepoint detection problem \eqref{disorder-problem} to an optimal stopping problem.
Before stating the main result in Section~\ref{s:reduction-theorem}, we carry out the following transformations.
First, we show that it suffices to maximize the probability that the changepoint is covered by the left half $(\tau-h,\tau]$ of the interval, as the probability $\P(\theta\in(\tau,\tau+h))$ does not depend on $\tau$. 
Next, applying an integral transformation to the observable process $X$, we convert fractional Brownian motion into standard Brownian motion, which makes it possible to reduce the original problem to a changepoint detection problem for standard Brownian motion with nonlinear drift. 
Finally, by means of a change of measure, we reduce the problem to an optimal stopping problem for the moving average of the likelihood ratio process.

\subsection{Probability of covering the changepoint with the right half of the interval}
\label{s:right-prob}

We can restrict attention to stopping times $\tau\in\S$ such that $h\le\tau\le T-h$, since it is clearly not optimal to stop earlier than $h$ or later than $T-h$ (replacing $\tau$ with $(\tau\vee h)\wedge(T-h)$ does not reduce the changepoint coverage probability).

\begin{proposition}
\label{p:right-prob}
For any stopping time $\tau\in\S$ such that $\tau\le T-h$, we have
\[
\P(\theta \in (\tau,\tau+h)) = \frac hT.
\]
\end{proposition}

\begin{proof}
For $s\in[0,T]$, denote by $\P^s(\cdot)$ the regular conditional probability%
\footnote{The changepoint detection problem can be set up on the set of random outcomes $\Omega = [0,T]\times C([0,T])$ with the Borel $\sigma$-algebra.
Then standard measure-theoretic results ensure that the regular conditional probability exists.}
$\P(\,\cdot\mid \theta=s)$.
Then the measure $\P$ can be represented as the average of the measures $\P^s$ with respect to the prior distribution of the changepoint:
\[
\P(A) = \frac1T \int_0^T \P^s(A) ds, \qquad A \in \F.
\]
Hence,
\[
\P(\theta \in (\tau,\tau+h)) = \frac1T \int_0^T \P^s(s-h<\tau< s)ds = \frac1T \int_0^T \P^T(s-h<\tau< s)ds = \frac hT,
\]
where in the second equality we used that $\P^s(A)=\P^T(A)$ for $A\in \F^X_s$, and in the third equality we used Fubini’s theorem.
\end{proof}

The above proposition implies that instead of the original problem \eqref{disorder-problem}, it suffices to consider the problem
\begin{equation}
\label{V}
V = \frac Th \sup_{\tau\in\S^h} \P(\theta \in (\tau-h,\tau]),
\end{equation}
where $\S^h\subset\S$ denotes the set of stopping times $\tau$ satisfying $h\le\tau\le T-h$.

\subsection{Reduction to a changepoint detection problem for standard Brownian motion}
\label{s:sbm-reduction}

Denote by ${}_2F_1(a,b,c,z)$ the Gauss hypergeometric function and by $\Gamma(x)$ the gamma function.
Recall that for $z\in\mathbb{C}$ with $|z|<1$ and $c\notin \mathbb{Z}_-$, the Gauss hypergeometric function is defined by the series
\begin{equation}
\label{gauss}
{}_2F_1(a,b,c,z) = \sum_{n=0}^\infty \frac{(a)_n(b)_n}{(c)_n} \frac{z^n}{n!},
\end{equation}
where $(q)_n = q(q+1)\cdot\ldots\cdot(q+n-1)$ and $(q)_0=1$.

Define the transformation kernel
\[
K(t,s) = C_H \left((t-s)\frac st\right)^{\frac12-H} {}_2F_1\left(\frac12-H,\ 1,\ \frac32-H,\ \frac{t-s}{t}\right), \qquad t\ge s\ge0,
\]
where
\[
C_H = \left(\frac{\Gamma(2-2H)}{2H\Gamma(\frac12+H)(\Gamma(\frac32-H))^3}\right)^{\frac12}.
\]
According to the deconvolution representation (see~\cite{Jost06} and Remark~\ref{r:jost} below), the process
\[
B_t = \int_0^t K(t,s) d B_s^H, \qquad t\ge 0,
\]
is a standard Brownian motion, and the filtrations generated by the processes $B^H$ and $B$ coincide.
(See~\cite{Jost06} for the definition of the integral with respect to fractional Brownian motion used here.)

Apply the same transformation to the observable process $X_t$ and define the process
\[
Y_t = \int_0^t K(t,s) d X_s = \int_0^t \mu K(t,s)\I(s> \theta) ds + B_t = \int_0^t \mu(u,\theta) du + B_t,
\]
where
\begin{equation}
\label{mu}  
\mu(u,s) = \mu C_H s^{\frac12-H} g'(u/s)\I(u> s)
\end{equation}
with the function
\begin{equation}
\label{g}
g(x) = x^{\frac32-H} \int_0^{1-\frac1x} (z(1-z))^{\frac12-H} {}_2F_1\left(\tfrac12-H,\ 1,\ \tfrac32-H,\ z\right) dz, \qquad x\ge1.
\end{equation}

Under the measure $\P^T$ introduced in the proof of Proposition~\ref{p:right-prob}, we have $X=B^H$ and $Y=B$ on $[0,T]$, so the filtrations generated by the processes $X$ and $Y$ coincide.
Since the measures $\P$ and $\P^T$ are equivalent on $\F^X_T$ (by Girsanov's theorem for fractional Brownian motion, see Section~\ref{s:lrma-problem} below), the same holds under $\P$.
Therefore, in the changepoint detection problem under consideration, one may equivalently assume that the observable process is $Y$.

\begin{figure}[h!]
\centering
\includegraphics[width=0.7\textwidth]{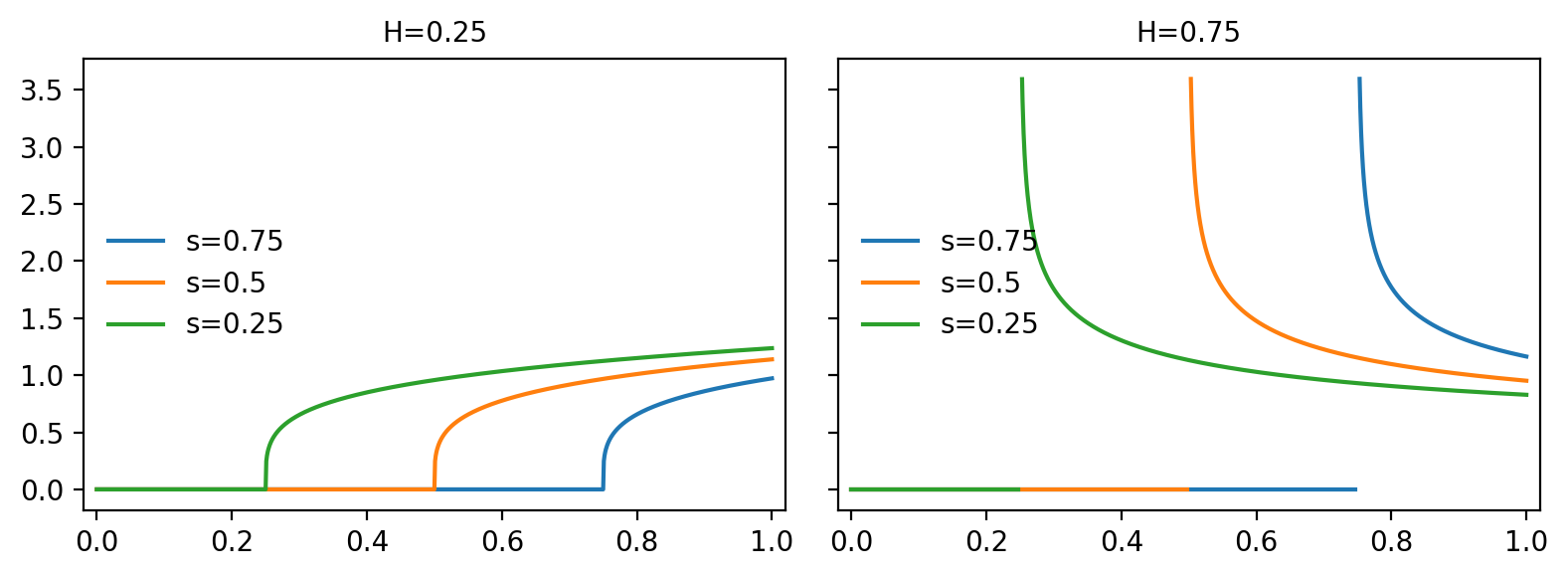}
\caption{The function $\mu(u,s)$ for $H=\frac14,\frac34$ and parameters $\mu=1$, $T=1$.}
\label{f:mu}
\end{figure}

Thus, problem \eqref{V} reduces to a changepoint detection problem for a standard Brownian motion $B$ in which a nonlinear drift $\mu(t,\theta)$ appears at time $\theta$. 
Figure~\ref{f:mu} shows the function $\mu(u,s)$.
Note that $\mu(u,s) = \mu\I(u>s)$ in the case $H=\frac12$.

\begin{remark}
\label{r:jost}
In \cite{Jost06}, a different but equivalent form of the kernel $K$ was used:
\[
\tilde K(t,s)  = C_H (t-s)^{\frac12-H} {}_2F_1\left(\frac12-H,\ \frac12-H,\ \frac32-H,\ \frac{s-t}{s}\right).
\]
We have $K(t,s) = \tilde K(t,s)$ by Pfaff’s formula
\[
{}_2F_1(a,b,c,z) = (1-z)^{-a}{}_2F_1\left(a,c-b,c,\frac{z}{z-1}\right)
\]
(for $z\le -1$, the analytic continuation of ${}_2F_1(a,b,c,z)$ is used; see~\cite{Jost06}).
\end{remark}

\subsection{Optimal stopping problem for the likelihood ratio moving average}
\label{s:lrma-problem}

Let $\Pt$ denote the measure $\P^T$ introduced above, and $\Et$ denote the expectation with respect to $\Pt$.
Note that under $\Pt$, the process $Y$ is a standard Brownian motion on $[0,T]$.

Let $\P^s_t = \P^s\mid \F^X_t$ denote the restriction of $\P^s$ to the $\sigma$-algebra $\F^X_t$, and similarly $\Pt_t = \Pt\mid \F^X_t$.
By Girsanov’s theorem for fractional Brownian motion (see~\cite{NorrosValkeilaVirtamo99}), the measures $\Pt_t$ and $\P^s_t$ are equivalent with the Radon--Nikodym density
\[
L_t^s := \frac{d\P_t^s}{d\Pt_t} =
\left\{
\begin{aligned}
&\exp\left(\int_s^t \mu(u,s)d Y_u - \frac 12 \int_s^t \mu^2(u,s) du\right),\quad \text{if}\ t> s,\\
&1,\quad \text{if}\ t\le s.
\end{aligned}
\right.
\]
Define the \emph{likelihood ratio moving average} process
\[
A_t = \frac1h \int_{t-h}^t L_t^s ds.
\]

\begin{proposition}
For any $\tau\in\S^h$, we have
\[
\P(\theta \in (\tau-h,\tau]) = \frac{h}{T} \Et A_\tau.
\]
\end{proposition}

\begin{proof}
This follows from the chain of equalities
\begin{multline*}
\P(\theta\in(\tau-h,\tau]) =
\frac1T \int_0^{T-h} \P^s(\tau\in[s,s+h)) ds  \\=
\frac1T \Et\int_0^{T-h} (L_{s+h}^s \I(\tau< s+h) - L_s^s\I(\tau<s))ds \\ =
\frac1T \Et\int_0^{T-h} \Et(L_{s+h}^s \I(\tau< s+h) - \I(\tau<s) \mid \F^X_\tau)ds \\ =
\frac1T \Et\int_0^{T-h} (L_{\tau}^s \I(\tau< s+h) - \I(\tau<s))ds =
\frac1T \Et \int_{\tau-h}^{\tau} L_\tau^s ds=
\frac{h}{T} \Et A_\tau.
\end{multline*}  
\end{proof}

The above proposition implies that problem \eqref{V} is equivalent to the optimal stopping problem for the process $A_t$, namely
\begin{equation}
\label{V-A}
V = \sup_{\tau\in\S^h} \Et A_\tau.
\end{equation}

\begin{remark}
\label{r:markov-problem}
Now one can see the role of the optimality criterion \eqref{disorder-problem} in the whole problem.
Since $A_t$ is measurable with respect to $\F^Y_{[t-h,t]} := \sigma(Y_s \mid s\in[t-h,t])$, problem \eqref{V-A} can be viewed as a Markov optimal stopping problem in which the state of the process at time $t$ is determined by the trajectory fragment $(Y_s)_{t-h\le s\le t}$.
Consequently, the optimal stopping rule depends on a fragment of the trajectory of a fixed length $h$.

If instead of the criterion \eqref{disorder-problem} we used the mean detection delay $\E (\tau-\theta)^+$ (plus an additional term penalizing false alarms), then the analogous Markov formulation of problem \eqref{V-A} would depend on the entire past history $Y_t$, $t\le\tau$. 
Indeed, one can show that
\[
\E(\tau-\theta)^+ = \frac1T \Et\int_0^\tau \int_0^t L^s_t ds dt
\]
and the statistic $\int_0^t L^s_t ds$ depends on the whole path $(Y_u)_{u\le t}$.
\end{remark}

\subsection{Main result on the reduction to an optimal stopping problem}
\label{s:reduction-theorem}

\begin{theorem}
\label{main-theorem}
The optimal stopping problem \eqref{V-A} admits a solution, and its optimal stopping time $\tau^*$ maximizes $\P(|\theta-\tau|\le h)$ over all $\tau\in\S$, with
\[
\P(|\theta-\tau^*|\le h) = \frac hT(1+V),
\]
where $V$ is the value of problem \eqref{V-A}.
\end{theorem}

The second part of the theorem follows immediately from the preceding transformations, so it remains to prove that a solution to problem \eqref{V-A} exists, i.e., that the supremum is attained.
This will follow from general results in optimal stopping theory, but to apply them we need auxiliary bounds for the function $\mu(u,s)$ and its derivatives.

\begin{lemma}
\label{l:mu-bound}
There exists a constant $c>0$ (which depends on $H$ and $\mu$) such that for all $0< s \le u \le T$ we have
\[
|\mu(u,s)| \le c (u-s)^{\frac12-H}.
\]
\end{lemma}

\begin{proof}
Let $f(z) = {}_2F_1(\frac12-H,1,\frac32-H,z)$, $z\in[0,1)$. 
For the function $g(x)$ defined in \eqref{g}, we have
\begin{equation}
\label{g-prime}
g'(x) = \left(\frac32-H\right) x^{\frac12-H}\int_0^{1-\frac1x}(z(1-z))^{\frac12-H} f(z) dz + x^{H-\frac32}(x-1)^{\frac12-H}f\left(1-\frac1x\right).
\end{equation}
Substituting this into $\mu(u,s) = \mu C_H s^{\frac12-H} g'(u/s)\I(u>s)$, we obtain for $u> s$
\begin{multline}
\label{mu-full}
\mu(u,s) = \mu C_H\biggl(\left(\tfrac32-H\right) u^{\frac12-H}\int_0^{1-\frac su}(z(1-z))^{\frac12-H} f(z) dz \\+
u^{H-\frac 32}s^{\frac32-H}(u-s)^{\frac12-H}f\left(1-\tfrac su\right) \biggr).
\end{multline}
From the series representation \eqref{gauss}, for $z\in[0,1)$ we find
\begin{equation}
\label{f-series}
f(z) = 1+\left(\frac12-H\right)\sum_{n=1}^\infty\frac{z^n}{\frac12-H+n}.
\end{equation}
Since $|\frac12-H|(\frac12-H+n)^{-1} \le \frac 1n$ for $n\ge1$, we get the bound
\[
|f(z)|\le 1-\ln(1-z).
\]
It follows that the functions $\int_0^{1-\frac1x} (z(1-z))^{\frac12-H} f(z) dz$ and $x^{H-\frac32}f(1-\frac1x)$ are bounded for $x\ge 1$, and also $\int_0^y (z(1-z))^{1/2-H}f(z) dz=O(y^{3/2-H})$ as $y\to0$.
Therefore, for some constant $\kappa$, we have
\[
|g'(x)| \le \kappa (x-1)^{\frac12-H}.
\]
Substituting this estimate into the definition of $\mu(u,s)$ yields the desired inequality.
\end{proof}

In what follows, by \eqref{mu-full}, we set
\begin{equation}
\label{mu-u-0}
\mu(u,0) := \lim_{s\downarrow 0}\mu(u,s)=\mu C_H\left(\frac32-H\right)u^{\frac12-H}\int_0^1(z(1-z))^{\frac12-H}f(z)dz.
\end{equation}
Observe that then the bound of Lemma~\ref{l:mu-bound} extends to $s=0$ by continuity.

From now on, let $c$ denote a constant which may differ from line to line.

\begin{lemma}
\label{l:mu-derivatives}
For all $0<s<u\le T$, the following inequalities hold:
\begin{align}
\label{mu-du}
|\partial_u \mu(u,s)| &\le c (u-s)^{-\frac12-H},\\
\label{mu-ds}
|\partial_s \mu(u,s)| &\le c\left((u-s)^{-\frac12-H} + \frac{s^{\frac12-H}}{u}\right).
\end{align}
\end{lemma}

\begin{proof}
Let $f(z)$ be the same as in the proof of Lemma~\ref{l:mu-bound}.
Differentiating \eqref{f-series} and using that $\bigl|\frac12-H\bigr| n \bigl(\frac12-H+n\bigr)^{-1}\le 1$ for $n\ge1$, we obtain
\[
|f'(z)| \le \frac1{1-z},\qquad z\in[0,1).
\]
In particular, using that $|f(z)|\le 1-\ln(1-z)$, for $0<s<u$, we have
\begin{equation}
\label{f-bounds-su}
\Bigl|f\Bigl(1-\frac su\Bigr)\Bigr| \le 1+\ln\frac us,\qquad
\Bigl|f'\Bigl(1-\frac su\Bigr)\Bigr| \le \frac us.
\end{equation}
Let us prove \eqref{mu-du}.
From \eqref{mu}, $\partial_u\mu(u,s) = \mu C_H s^{-\frac12-H} g''(u/s)$ for $u>s$.
Differentiating the expression for $g'(x)$ in \eqref{g-prime}, we find, for $x>1$,
\begin{multline*}
g''(x) = \Bigl(\tfrac32-H\Bigr)\Bigl(\tfrac12-H\Bigr)x^{-\frac12-H} \int_0^{1-\frac1x}(z(1-z))^{\frac12-H}f(z)dz \\+
\Bigl(\tfrac12-H\Bigr)x^{H-\frac32}(x-1)^{-\frac12-H}f\Bigl(1-\tfrac1x\Bigr) + x^{H-\frac72}(x-1)^{\frac12-H}f'\Bigl(1-\tfrac1x\Bigr).
\end{multline*}
The first term is bounded by $cx^{-\frac12-H}\le c(x-1)^{-\frac12-H}$.
In the second term, $|f(1-\frac1x)|\le 1 + \ln x$ and $x^{H-\frac32}(1+\ln x)\le c$ for $x\ge1$, so it is bounded by $c(x-1)^{-\frac12-H}$.
In the third term, $|f'(1-\frac1x)|\le x$, so it is bounded by $x^{H-\frac52}(x-1)^{\frac12-H}\le (x-1)^{-\frac12-H}$.
Consequently, $|g''(x)|\le c(x-1)^{-\frac12-H}$ for all $x>1$, and
\[
|\partial_u\mu(u,s)| \le cs^{-\frac12-H}\Bigl(\frac us-1\Bigr)^{-\frac12-H} = c(u-s)^{-\frac12-H}.
\]

Let us prove \eqref{mu-ds}.
Differentiating \eqref{mu-full} with respect to $s$, we find 
\begin{multline*}
\partial_s\mu(u,s) \\=
-\mu C_H u^{H-\frac32}s^{\frac32-H} \left(\Bigl(\tfrac12-H\Bigr)(u-s)^{-\frac12-H}f\Bigl(1-\tfrac su\Bigr) + \frac{(u-s)^{\frac12-H}}{u}f'\Bigl(1-\tfrac su\Bigr)\right).
\end{multline*}
By \eqref{f-bounds-su}, the first term in the parentheses multiplied by $u^{H-\frac32}s^{\frac32-H}$ does not exceed
\[
c(u-s)^{-\frac12-H}\Bigl(\frac su\Bigr)^{\frac32-H}\Bigl(1+\ln\frac us\Bigr) \le c'(u-s)^{-\frac12-H},
\]
since the function $w^{\frac32-H}(1+\ln\frac1w)$ is bounded on $(0,1]$.
The second term multiplied by $u^{H-\frac32}s^{\frac32-H}$ does not exceed
\begin{equation}
\label{p:error:e1}
u^{H-\frac32}s^{\frac12-H}(u-s)^{\frac12-H}.
\end{equation}
If $s\ge u/2$, then $s^{\frac12-H}\le\sqrt2\,u^{\frac12-H}$, and \eqref{p:error:e1} is bounded by
\[
\sqrt2\,(u-s)^{\frac12-H}u^{-1}\le\sqrt2\,(u-s)^{-\frac12-H}.
\]
If $s<u/2$, then $(u-s)^{\frac12-H}\le\sqrt2\,u^{\frac12-H}$, and \eqref{p:error:e1} is bounded by $\sqrt2\,s^{\frac12-H}u^{-1}$.
Combining the estimates, we obtain \eqref{mu-ds}.
\end{proof}

\begin{proof}[Proof of Theorem~\ref{main-theorem}]
Assume $T=1$ (the general case is considered in the same way).
According to standard results on the existence of solutions to optimal stopping problems (see Theorem 2.2 in \cite{PeskirShiryaev06}), it suffices to show that the process $A_t$ is continuous and 
\begin{equation}
\label{supA-bound}  
\Et \sup_{h\le t\le T-h} A_t < \infty.
\end{equation}
We first prove the continuity.
Recall that $\mu(u,s)=0$ for $u\le s$.
For $s\in(0,1]$ and $t\in[0,1]$, put
\[
G_t^s = \int_0^t \mu(u,s) dY_u, \qquad v(s,t) = \int_0^t \mu^2(u,s) du,
\]
so that $L_t^s = \exp(G_t^s - \frac12 v(s,t))$ (in particular, $G_t^s = v(s,t) = 0$ for $t\le s$).
Let $\delta = 1\wedge (2-2H)$.
By Lemma~\ref{l:mu-bound}, for any $s\in(0,1]$ and $0\le t_1<t_2\le 1$ we have
\begin{equation}
\label{G-t}
\Et(G^s_{t_1}-G^s_{t_2})^2 =\int_{t_1}^{t_2} \mu^2(u,s) du \le c |t_1-t_2|^\delta,
\end{equation}
where the constant $c$ does not depend on $s$.
Let us show that, similarly, for any $0<s_1<s_2\le 1$ and $t\in[0,1]$,
\begin{equation}
\label{G-s}
\Et(G^{s_1}_{t}-G^{s_2}_{t})^2 = \int_0^t (\mu(u,s_1) - \mu(u,s_2))^2 du \le c |s_1-s_2|^\delta.
\end{equation}
Put $\rho = s_2-s_1$.
For $u\in(s_1,s_2+\rho]$, Lemma \ref{l:mu-bound} gives
\[
|\mu(u,s_1) - \mu(u,s_2)| \le c\bigl((u-s_1)^{\frac12-H} + (u-s_2)^{\frac12-H}\I(u>s_2)\bigr),
\]
so the contribution of this interval to the integral in \eqref{G-s} does not exceed $c\rho^{2-2H}$.
For $u>s_2+\rho$, we use the bound \eqref{mu-ds} for $\partial_s\mu(u,s)$ from Lemma~\ref{l:mu-derivatives}, which gives
\begin{multline*}
|\mu(u,s_1) - \mu(u,s_2)| \le \int_{s_1}^{s_2} |\partial_r\mu(u,r)| dr
\le c\rho (u-s_2)^{-\frac12-H} + \frac cu \int_{s_1}^{s_2} r^{\frac12-H} dr\\
\le c\rho (u-s_2)^{-\frac12-H} + \frac cu \rho^{1\wedge(\frac32-H)}.
\end{multline*}
Since $\int_\rho^\infty x^{-1-2H}dx = c\rho^{-2H}$ and $\int_\rho^\infty u^{-2}du = \rho^{-1}$, the contribution of the integrand for $u> s_2+\rho$ to the integral in \eqref{G-s} does not exceed $c(\rho^{2-2H} + \rho^{\delta})$, which proves \eqref{G-s}.

The random variables $G_t^s$ are jointly Gaussian, so \eqref{G-t} and \eqref{G-s} imply that for any $p\ge1$ and any $s_i\in(0,1]$, $t_i\in[0,1]$, $i=1,2$,
\[
\Et|G^{s_1}_{t_1}-G^{s_2}_{t_2}|^{2p} \le c_p (|s_1-s_2| + |t_1-t_2|)^{p\delta}.
\]
Taking $p>2/\delta$, by the Kolmogorov--Chentsov theorem we obtain that the random field $G_t^s$ has a modification which is uniformly continuous on the set $(0,1]\times[0,1]$, and we use this modification in the definition of $L_t^s$.
Since $v(s,t) = \Et (G_t^s)^2$, the function $v(s,t)$ is bounded and, by \eqref{G-t}, \eqref{G-s}, uniformly continuous on the same set.
Consequently, almost surely, $L_t^s$ is a bounded and uniformly continuous function of $(s,t)$, and hence $A_t = \frac1h\int_{t-h}^t L_t^s ds$ is continuous in $t\in[h,1-h]$.

To prove \eqref{supA-bound}, observe that for each $s\in(0,1)$ the process $(L_t^s)_{t\in[s,1]}$ is a non-negative martingale, so by Doob's inequality
\[
\Et \sup_{t\in[s,1]} L_t^s \le 2 (\Et (L_1^s)^2)^{\frac12} = 2 e^{\frac12 v(s,1)},
\]
where the right-hand side is bounded uniformly in $s$ by Lemma~\ref{l:mu-bound}.
Therefore,
\[
\Et \sup_{h\le t\le 1-h} A_t \le \frac1h \int_0^1 \Et \sup_{t\in[s,1]} L_t^s ds < \infty.
\]
\end{proof}

\section{Discretization of the optimal stopping problem}
\label{sec:discrete}

To solve problem \eqref{V-A} numerically, we consider its discrete-time version. 
We partition the interval $[0,T]$ into $N$ steps of length $\Delta t = T/N$ and allow stopping only at moments of time $t_n = n\Delta t$.
Denote by $d=h/\Delta t$ the number of steps contained in half of the covering interval.
To simplify the exposition, we shall assume that $d$ is an integer.

We approximate the integral in the definition of the process $A$ by a finite sum, which yields the following approximation of the value:
\[
V \approx \sup_{\nu\in\S^N}\Et \left(\frac1d\sum_{k=\nu-d}^{\nu-1} e^{\xi_\nu^k} \right),
\]
where $\S^N$ is the family of stopping times of the filtration $(\F^X_{n\Delta t})_{n=0}^N$ taking values in the set $\mathbb T^N =\{d, d+1,\ldots,N-d\}$, and $\xi_n^k$ are Gaussian (under $\Pt$) random variables
\[
\xi_n^k = \int_{t_k}^{t_n} \mu(u,t_k)d Y_u - \frac 12 \int_{t_k}^{t_n} \mu^2(u,t_k) du
\]
($n\in\mathbb{T}^N$, $k=n-d,\dots,n-1$). 
Approximating the integrals by finite sums again, we obtain $\xi_n^k\approx R_n^k$ with Gaussian random variables
\begin{equation}
\label{R}
R_n^k = \sum_{m=k+1}^n \left(\mu(t_m, t_k)\Delta Y_{t_m} - \frac{\Delta t}2 \mu^2(t_m,t_k)\right),
\end{equation}
where $\Delta Y_{t_m} = Y_{t_m} - Y_{t_{m-1}}$.
This yields the approximation $V\approx V^N$ with the optimal stopping problem
\begin{equation}
\label{discrete}
V^N = \sup_{\nu\in\S^N}\Et A^N_\nu,
\end{equation}
where
\[
A^N_n = \frac1d \sum_{k=n-d}^{n-1} e^{R_n^k}.
\]

The problem $V^N$ is a Markov optimal stopping problem in which the state of the system at time $t_n$ for $n\in\mathbb{T}^N$ is determined by the $d$-dimensional Gaussian vector
\[
Z_n = (\Delta Y_{t_{n-d+1}},\dots,\Delta Y_{t_n}).
\]
According to the general theory of optimal stopping problems, an optimal stopping time $\nu^*$ exists and can be represented as the first hitting time of a certain stopping region $D\subset\mathbb{T}^N\times\R^d$, i.e.
\[
\nu^* = \min\{n\in\mathbb T^N: (n, Z_n) \in D\}. 
\]

In what follows, we will numerically solve problem \eqref{discrete}, whose value differs from that of problem \eqref{V-A} by the discretization error. 
The following result provides an estimate of this error.

\begin{proposition}
\label{p:error}
Fix $h$, let $\gamma = \min(\frac12, 1-H)$, and let $N\to\infty$ in such a way that $d=hN/T$ is an integer. Then
\[
|V - V^N| = O\left(\frac 1{N^\gamma}\right).
\]
\end{proposition}

Here we give a proof for $H=\frac12$, as it is much shorter than in the general case.
The complete proof is given in the Appendix.

Note that in the case $H=\frac12$, we have $K(t,s)=1$ for all $t,s$, hence $Y_t = X_t$, and $X_t$ is a standard Brownian motion under the measure $\Pt$.
So in this case
\[
A_t = \frac1h \int_{t-h}^t e^{\mu (X_t - X_s) - \frac{\mu^2}{2} (t-s)} ds,
\]
and the sequence $A_n^N$ is given by
\[
A_n^N = \frac1d \sum_{k=n-d}^{n-1} e^{\mu (X_{t_n} - X_{t_k}) - \frac{\mu^2}{2} (t_n - t_k)}.
\]

\begin{proof}[Proof for $H=\frac12$.]
For simplicity, assume $T=1$; for arbitrary $T$, the argument remains the same.
By Girsanov’s theorem, the process $e^{\mu X_t - \frac{\mu^2}{2}t}$ is the density process of the measure $\P^0$ with respect to $\Pt$.
The process $W_t = X_t - \mu t$ is a standard Brownian motion under $\P^0$.
Then for any stopping time $\tau\in\S^h$ we have
\[
\Et A_\tau = \frac1h \E^0 \int_{\tau-h}^\tau e^{-\mu W_s - \frac{\mu^2}{2} s} ds,
\]
where $\E^0$ denotes expectation under $\P^0$.

Let $\tau^*$ be the optimal stopping time in problem \eqref{V-A}, and let $\tau = \lceil\tau^*/\Delta t\rceil\Delta t$ be the first moment of time of the form $n\Delta t$ greater than or equal to $\tau^*$. 
Assuming $\Delta t < h$, we obtain the estimate
\begin{equation}
\label{discr-1}
\Et (A_{\tau^*} - A_\tau) = \frac1h \E^0 \left(\int_{\tau^*-h}^{\tau-h} e^{-\mu W_s - \frac{\mu^2}{2} s} ds - \int_{\tau^*}^{\tau} e^{-\mu W_s - \frac{\mu^2}{2} s} ds\right) \le c_1\Delta t,
\end{equation}
where one may take $c_1 = \frac2h\E^0 \sup_{t\in[0,1]} e^{-\mu W_t - \frac{\mu^2}{2} t}$. 

Next, we show that for some constant $c_2$, independent of $\Delta t$, and for any stopping time $\nu\in\S^N$, we have the inequality
\begin{equation}
\label{discr-2}  
\Et |A_{\nu\Delta t} - A^N_\nu| \le c_2\sqrt{\Delta t}.
\end{equation}
Applying the change of measure again, we obtain
\[
\Et |A_{\nu\Delta t} - A^N_{\nu}| =
\E^0 \biggl|\frac1h\int_{\nu\Delta t - h}^{\nu\Delta t} e^{-\mu W_s - \frac{\mu^2}{2} s} ds - \frac1d \sum_{k=\nu - d}^{\nu - 1} e^{-\mu W_{t_k} - \frac{\mu^2}{2} t_k} \biggr|.
\]
With the notation $s'=\lfloor s/\Delta t\rfloor\Delta t$ for $s\in[0,1]$, we can write
\[
\frac1d \sum_{k=\nu - d}^{\nu - 1} e^{-\mu W_{t_k} - \frac{\mu^2}{2} t_k} = \frac1h \int_{\nu\Delta t - h}^{\nu\Delta t} e^{-\mu W_{s'} - \frac{\mu^2}{2} s'} ds,
\]
which yields
\[
\Et |A_{\nu\Delta t} - A^N_{\nu}| \le \frac1h \E^0 \int_0^1 |e^{-\mu W_s - \frac{\mu^2}{2} s} - e^{-\mu W_{s'} - \frac{\mu^2}{2} s'}| ds.
\]
Using the inequality $|e^x - e^y| \le \frac12 (e^x + e^y)|x-y|$, the Cauchy--Schwarz inequality, and the triangle inequality in $L^2$, we obtain
\begin{multline*}
\E^0 |e^{-\mu W_s - \frac{\mu^2}{2} s} - e^{-\mu W_{s'} - \frac{\mu^2}{2} s'}| \\\le
\frac12 \Bigl(\|e^{-\mu W_s - \frac{\mu^2}{2} s}\| + \|e^{-\mu W_{s'} - \frac{\mu^2}{2} s'}\|\Bigr) \times \Bigl( \mu\|W_s-W_{s'}\| + \frac{\mu^2}2 |s-s'| \Bigr) \\\le
e^{\frac{\mu^2}{2}} \Bigl(\mu\sqrt{\Delta t}+\frac{\mu^2}{2}\Delta t\Bigr),
\end{multline*}
which implies \eqref{discr-2}.

Combining estimates \eqref{discr-1} and \eqref{discr-2}, we obtain that if $\nu^*$ is the optimal stopping time in problem \eqref{discrete}, then
\begin{align*}
&V  \ge \Et A_{\nu^*\Delta t} \ge \Et A^N_{\nu^*} - c_2\sqrt{\Delta t} = V^N - c_2\sqrt{\Delta t},\\
&V^N \ge \Et A_{\tau/\Delta t}^N \ge \Et A_{\tau} - c_2\sqrt{\Delta t} \ge V - c_1 \Delta t - c_2\sqrt{\Delta t},
\end{align*}
which proves the claim.
\end{proof}

\section{Numerical solution}
\label{sec:numerical}

We solve the discretized optimal stopping problem \eqref{discrete} by a deep learning approach.
The solution consists of two parts.
In the primal part, we parametrize randomized stopping times by a neural network and optimize the network parameters.
This gives a lower bound $\underline V^N$ for the value $V^N$.
In the dual part, we parametrize a family of martingales by another neural network.
By the duality relation for optimal stopping problems, this provides an upper bound $\overline V^N$ for $V^N$.
The two bounds bracket $V^N$, and allow us to control the accuracy of the solution.
(However, we stress that this controls the accuracy of the solution of the discretized optimal stopping problem only.)

The primal part follows the approach of \cite{BeckerCheridito+19}, and the dual part is based on the martingale duality for optimal stopping problems developed in \cite{Rogers02,HaughKogan04}.

\subsection{Optimal stopping time and a lower bound for the value}

In order to apply the deep learning approach and use a gradient method for training a neural network, we consider a randomized version of the optimal stopping problem.
The introduction of randomization allows us to differentiate the value of the problem with respect to the neural network parameters.

By a \emph{randomized stopping time} we mean an adapted sequence $\lambda=(\lambda_n)_{n=0}^{N}$ such that $\lambda_n$ takes values in $[0,1]$ and is interpreted as the conditional probability of stopping at time $n$, given that the observation has continued up to time $n-1$.
Any discrete stopping time $\nu$ can be regarded as a randomized stopping time for which $\lambda_n$ takes only the values 0 or 1.

For an arbitrary random sequence $\xi_n$, we use the notation
\[
\xi_\lambda = \sum_{n=0}^N \xi_n \lambda_n\prod_{i=0}^{n-1} (1-\lambda_i),
\]
which represents the value of the stopped process averaged over the randomization.

Let $\Lambda^N$ denote the set of all randomized stopping times of the form
\begin{equation}
\label{lambda}
\lambda_n = \lambda(t_n, Z_n),\qquad n \in \mathbb{T}^N,
\end{equation}
where $\lambda(t,z)$, $z\in\R^d$, is a deterministic function, with $\lambda(t,z) = 0$ for $t<h$ and $\lambda(t,z) = 1$ for $t\ge T-h$.
Randomization does not improve the value of the optimal stopping problem, so we have
\begin{equation}
\label{V-rand}
V^N = \sup_{\lambda\in\Lambda^N}\Et A^N_\lambda.
\end{equation}

Thus, the optimal stopping problem $V^N$ reduces to finding the optimal function $\lambda^*(t_n,z)$.
We approximate $\lambda^*$ by a neural network $\lambda(t_n, z; p)$ with parameter vector $p$ (see Section~\ref{sec:technical} below for details).
The problem then reduces to finding parameters $p^*$ that maximize the function
\begin{equation}
\label{lambda-value}
J(p) := \Et A^N_{\lambda(\cdot,Z;p)} = 
\frac1{d}\Et \left(\sum_{n=d}^{N-d} \sum_{k=n-d}^{n-1} e^{R_n^k(Z_n)} \lambda(t_n,Z_n;p) \prod_{i=d}^{n-1} (1-\lambda(t_i,Z_i;p))\right),
\end{equation}
where $R_n^k$ is defined in \eqref{R}.

We maximize $J(p)$ by the method of stochastic approximation. 
Observe that $J$ is locally Lipschitz, and for almost every $p$
\[
\nabla_p J(p) = \Et \nabla_p A^N_{\lambda(\cdot,Z;p)}.
\]
Hence, for independent trajectories $Z^{(1)},\dots,Z^{(M)}$ of the sequence $(Z_n)_{n=d}^{N-d}$, the quantity
\begin{equation}
\label{grad-estimator}
\hat g(p) = \frac1M \sum_{i=1}^M \nabla_p A^N_{\lambda(\cdot,Z^{(i)};p)}
\end{equation}
is an unbiased estimator of $\nabla_p J(p)$, and the gradient entering this formula can be evaluated by automatic differentiation.

Starting from an initial vector $p_1$, the parameters are updated by a stochastic gradient iteration.
In the basic form of the method, we put
\begin{equation}
\label{sgd}
p_{k+1} = p_k + \alpha_k \hat g_k,
\end{equation}
where $\hat g_k$ is the estimator \eqref{grad-estimator} evaluated at $p_k$ on a batch of $M$ trajectories generated anew at each step.
If the step sizes $\alpha_k>0$ satisfy the Robbins--Monro conditions \cite{RobbinsMonro51}
\begin{equation}
\label{robbins-monro}
\sum_{k=1}^\infty \alpha_k = \infty, \qquad \sum_{k=1}^\infty \alpha_k^2 < \infty,
\end{equation}
then, under suitable regularity conditions, the iterations converge to a stationary point $p^*$ of $J$. 

In actual computations we use the Adam algorithm \cite{KingmaBa15}, which yields faster convergence, although its theoretical guarantees are weaker. 
We do not provide a convergence analysis, but rather verify the accuracy of the solution by constructing an upper bound for the value (see the next subsection).

Training produces a function $\lambda^*(t,z) = \lambda(t,z;p_K)$ with values in $(0,1)$, where $p_K$ is the parameter vector after the last iteration.
Using it, we define an approximately optimal stopping time by
\[
\hat\nu = \min\{n\in\mathbb{T}^N : \lambda^*(t_n,Z_n) \ge c\} \wedge (N-d),
\]
where the threshold $c\in(0,1)$ is a scalar parameter.
For simplicity, we put $c=1/2$, but, in principle, it can be chosen by additional optimization (in our experiments such optimization did not give any significant improvement).
As a result, we obtain the lower bound for $V^N$:
\[
\underline V^N := \Et A_{\hat\nu}^N \le V^N,
\]
where the expectation can be evaluated using the Monte Carlo method on a new large batch of trajectories.

\subsection{Dual optimal stopping problem and an upper bound for the value}

Let $S=(S_n)_{n=d}^{N-d}$ denote the Snell envelope of the sequence $A_n^N$, i.e.,
\[
S_n = \esssup_{\nu\in\S^N,\,\nu\ge n} \Et(A_\nu^N \mid \F^X_{t_n}).
\]
The Snell envelope $S_n$ is the smallest supermartingale dominating $A_n^N$ (see~\cite{PeskirShiryaev06}). 
Let $S_n = S_d + M_n^* - C_n$ be its Doob decomposition into a martingale $M_n^*$ and a nondecreasing predictable sequence $C_n$ (the compensator), with $M_d^*=C_d = 0$.

Let $\M^N$ denote the set of all martingales $M=(M_n)_{n=d}^{N-d}$ with $M_d = 0$.
The following proposition is a version of the duality result obtained in \cite{HaughKogan04,Rogers02}.
The proof is analogous to the proofs in those papers, and we omit it.

\begin{proposition}
The following equality holds:
\begin{equation}
\label{dual}
V^N = \inf_{M\in\M^N} \Et \max_{d\le n\le N-d} (A_n^N - M_n),
\end{equation}
and the infimum is attained by $M^*$.
\end{proposition}

It follows from the proposition that, in order to obtain a good upper bound for $V^N$, it suffices to find a martingale that is close to the martingale $M^*$.
To this end, note that since $A_n^N$ is a function of the random vector $Z_n=(\Delta Y_{t_{n-d+1}},\dots,\Delta Y_{t_n})$, and the sequence $Z_n$ is Markov, the Snell envelope has the form $S_n = S(n, Z_n)$ for a deterministic function $S(n,z)$.
Consequently, the increments of the optimal martingale,
\[
\Delta M^*_n = S(n,Z_n) - \Et\bigl(S(n,Z_n) \mid \F^X_{t_{n-1}}\bigr),
\]
are functions of the pair $(Z_{n-1}, \Delta Y_{t_n})$.

The random variables $A^N_n$ are square-integrable under $\Pt$, and hence so are $S_n$ and $M^*_n$.
The increment $\Delta M^*_n$ has zero conditional mean given $\F^X_{t_{n-1}}$ and, conditionally on $\F^X_{t_{n-1}}$, is a square-integrable function of the Gaussian variable $\Delta Y_{t_n}$.
Expanding it in $L^2$ in the Hermite orthogonal basis associated with the standard Gaussian measure, we obtain
\[
\Delta M_n^* = \sum_{i=1}^\infty h_n^i \H_i \left(\frac{\Delta Y_{t_n}}{\sqrt{\Delta t}}\right),
\]
where $h_n^i=h_n^i(\Delta Y_{t_{n-d}},\dots,\Delta Y_{t_{n-1}})$ are functions, and $\H_i$ are the Hermite polynomials ($\H_i(x) = (-1)^i e^{\frac{x^2}2} \frac{d^i}{dx^i} e^{-\frac{x^2}2}$).

Conversely, any random sequence $M_n$ with $M_d=0$ and increments
\begin{equation}
\label{delta-M}
\Delta M_n = \sum_{i=1}^q h_n^i \H_i \left(\frac{\Delta Y_{t_n}}{\sqrt{\Delta t}}\right),
\end{equation}
where $q$ is finite and the functions $h_n^i$ are of the same form as above and satisfy $\Et|h_n^i| < \infty$ (which holds, in particular, if $h_n^i$ grow at most exponentially), is a martingale.
Substituting such a martingale into the right-hand side of \eqref{dual} yields an upper bound for $V^N$.

Thus, we reduce the problem to constructing the functions $h^i_n(z)$, $i=1,\dots,q$, for a fixed truncation order $q$.
We approximate them by a single neural network $h(t_{n-1},z;p)$ with values in $\R^q$ and choose the optimal parameters by minimizing
\begin{equation}
\label{dual-objective}
\Et\max_{d\le n\le N-d} \left(\frac1d \sum_{k=n-d}^{n-1} e^{R_n^k(Z_n)} - \sum_{k=d+1}^n\sum_{i=1}^q h^i(t_{k-1},Z_{k-1};p)
\H_i \left(\frac{\Delta Y_{t_k}}{\sqrt{\Delta t}}\right)\right).
\end{equation}
The minimization is carried out by the same method as above.

For the obtained parameter vector $p^*$, we then define the martingale $\widehat M_n$ by \eqref{delta-M} with $h_n^i = h^i(t_{n-1}, Z_{n-1}; p^*)$, and it gives us the upper bound
\[
\overline V^N := \Et \max_{d\le n\le N-d} (A_n^N - \widehat M_n) \ge V^N.
\]

\subsection{Implementation details and numerical examples}
\label{sec:technical}

In the primal problem, the function $\lambda(t,z;p)$ is represented by a multilayer perceptron with three fully connected hidden layers,
\[
\lambda(t,z;p) = (\sigma\circ L_4\circ\rho\circ L_3 \circ \rho \circ L_2 \circ \rho \circ L_1)(t, z),
\]
where $L_1\colon \R^{d+1}\to \R^\ell$, $L_2,L_3\colon \R^\ell\to\R^\ell$, $L_4\colon\R^\ell\to \R$ are affine maps whose coefficients constitute the parameter vector $p$.
By $\rho$ and $\sigma$ we denote the ReLU function and the logistic sigmoid, applied elementwise.
The width of the hidden layers is set to $\ell = 4\max(d, 8)$, so that the capacity of the network grows with the dimension of the input.
In order to ensure stopping by time $T-h$, we put $\lambda(T-h,z;p)\equiv 1$.

In the dual problem, a network of the same architecture is used, except that the output layer has dimension $q=5$ and no activation function is applied to it.
The depth and the values of the parameters $q$, $\ell$ were chosen by experimentation; we did not attempt to optimize the architecture.

The networks are trained with the Adam optimizer (see \cite{KingmaBa15}), which replaces the increment $\alpha_k \hat g_k$ in \eqref{sgd} by a preconditioned, momentum-averaged direction: with $G^{(1)}_0 = G^{(2)}_0 = 0$,
\[
G^{(1)}_k = \beta_1 G^{(1)}_{k-1} + (1-\beta_1) \hat g_k, \qquad
G^{(2)}_k = \beta_2 G^{(2)}_{k-1} + (1-\beta_2) \hat g_k^{2}, \qquad k \ge 1,
\]
and
\[
p_{k+1} = p_k + \alpha \frac{\widehat G^{(1)}_k}{\sqrt{\widehat G^{(2)}_k}+\delta},
\]
where $\widehat G^{(j)}_k = G^{(j)}_k/(1-\beta_j^{k})$. 
In the examples below we use the standard values $\beta_1 = 0.9$, $\beta_2 = 0.999$, $\delta = 10^{-8}$, the constant step size $\alpha = 10^{-3}$ (the learning rate), and $K = 1000$ iterations in both the primal and dual problems.
The batch size in \eqref{grad-estimator} is $M = 2^{13}$ trajectories.
After training, the bounds $\underline V^N$ and $\overline V^N$ are computed by the Monte Carlo method on a new batch of $M' = 2^{17}$ trajectories.

The experiments were carried out for the problem on $[0,1]$ with $N=100$ discretization steps, the nine combinations of the parameters $\mu = 1,2,3$ and $H = \frac14,\frac12,\frac34$, and the window sizes $d\in\{3,5,10,15,20,25\}$ (so that $h = d/N$ ranges from $0.03$ to $0.25$). 
The results are presented in Table~\ref{t:results} and Fig.~\ref{f:results}, which display the quantities
\[
\underline{P}^N = h(1+\underline{V}^N), \qquad \overline{P}^N = h(1+\overline{V}^N)
\]
that represent the discrete approximations of the lower and upper bounds for the probability of covering the changepoint by the optimal interval of length $2h$ (recall that the true probability is $h(1+V)$ by Theorem \ref{main-theorem}).
One can see that $\underline{P}^N$ and $\overline{P}^N$ are close to each other, which indicates that the obtained stopping times are nearly optimal for the discretized problem.

\section{Threshold stopping rules}
\label{sec:threshold}

The stopping rules obtained by the deep learning method are difficult to analyze qualitatively, since the trained neural networks effectively act as ``black boxes''.
It is therefore desirable to have some simple near-optimal rules.

In this section we demonstrate that a good approximation to the optimal stopping time is provided by \emph{threshold stopping rules} of a very simple structure:
\[
\nu_x = \min\{n \in \mathbb{T}^N : A_n^N \ge x\} \wedge (N-d),
\]
where $x>0$ is a parameter.

Rules of this type have a transparent interpretation.
By the Bayes formula, the posterior probability that the changepoint has occurred within the last $h$ units of time is
\[
\P(\theta \in (t-h,t] \mid \F^X_t) = \frac{A_t}{\frac1h \bigl(\int_0^t L^s_t ds + (T-t)\bigr)}.
\]
Thus, up to an adapted time-dependent normalization, the statistic $A_t$ measures the posterior probability of the event that the changepoint lies in the current window, and the rule $\nu_x$ declares the changepoint as soon as this statistic exceeds the threshold $x$.
This is a direct analogue of the classical Bayesian detection rules for standard Brownian motion, which stop when the posterior probability of the changepoint exceeds a threshold (see \cite{Shiryaev17-en}).

The optimal threshold $x^*$ can be found numerically by maximizing the Monte Carlo estimate of $\Et A^N_{\nu_x}$.
In our examples, we use $2^{17}$ trajectories to compute the expectation, and iterate over 200 values of $x$ given by 200 equally spaced quantiles of the distribution of $\max_{d\le n\le N-d} A_n^N$ (the quantiles are also found by simulation).
After the optimal value $x^*$ is found, the reported value of the expectation $\Et A^N_{\nu_{x^*}}$ is computed on a new batch of $2^{17}$ trajectories.

\begin{figure}[h]
\centering
\includegraphics[width=0.48\textwidth]{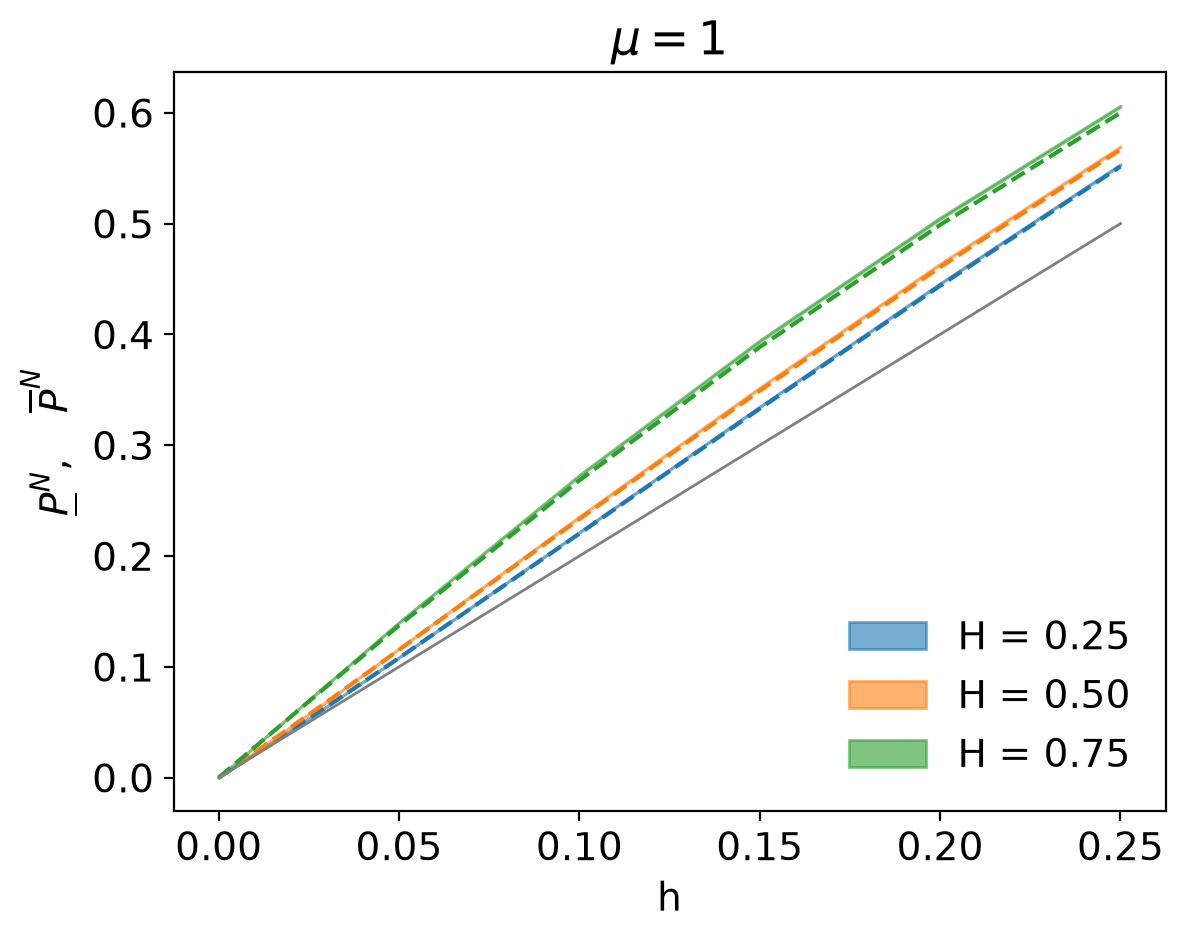}\hfill
\includegraphics[width=0.48\textwidth]{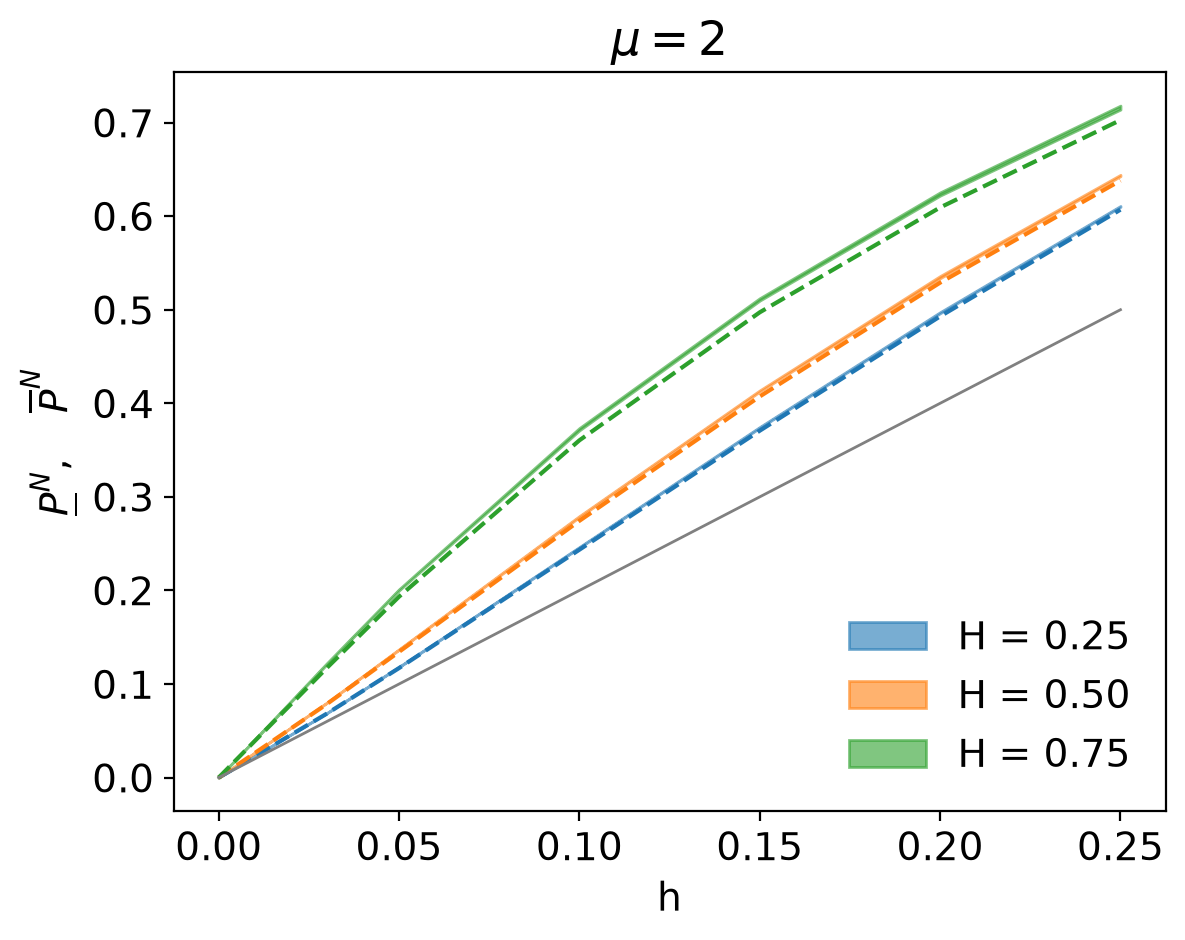}\\[2mm]
\includegraphics[width=0.48\textwidth]{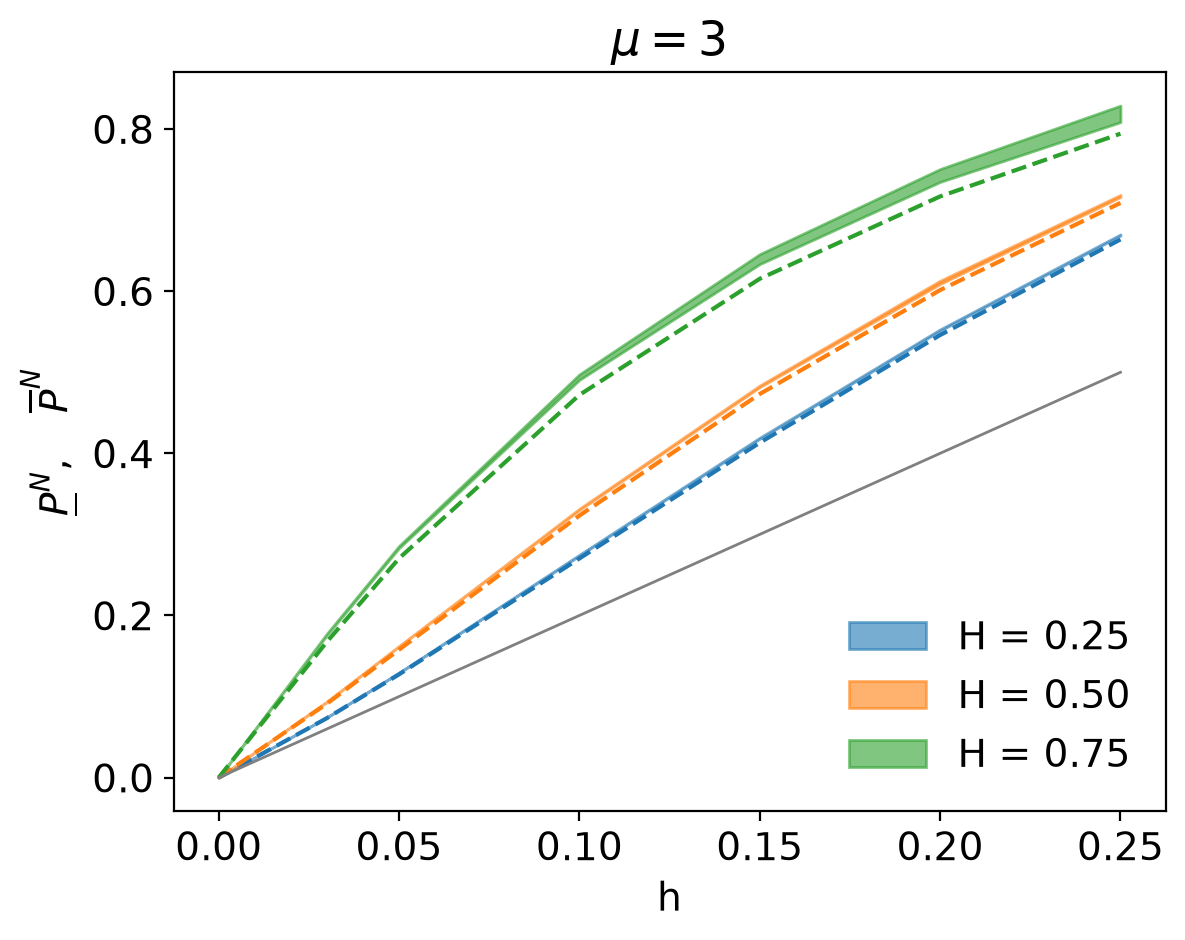}
\caption{The bounds $\underline{P}^N$ and $\overline{P}^N$ for different $\mu,H$ and $h$.
The shaded band shows the interval $[\underline{P}^N, \overline{P}^N]$ (in most configurations the two bounds are visually indistinguishable).
The dashed lines correspond to the threshold stopping rules.
The gray line is the line $2h$.}
\label{f:results}
\end{figure}

The results in Fig.~\ref{f:results} and Table~\ref{t:threshold} show that the corresponding discrete approximations of the coverage probabilities $P_{x^*} = h(1+\Et A^N_{\nu_{x^*}})$ attained by the threshold rules are close to those of the neural network rules in all configurations, with the relative difference from the lower bound $\underline{P}^N$ not exceeding $5\%$.

{\small
\begin{longtable}{|l|l|l|l|}
\caption{Bounds $\underline{P}^N$, $\overline{P}^N$ (the Monte Carlo standard errors are given in parentheses).
``Rel.\ width'' is the relative width $(\overline{P}^N - \underline{P}^N)/\underline{P}^N$ of the interval between the bounds.}
\label{t:results}\\
\hline
$h$ & $\underline{P}^N$ & $\overline{P}^N$ & rel.\ width \\ \hline
\multicolumn{4}{|c|}{$\mu=1.0$, $H=0.25$} \\ \hline
0.03 & $0.0642$ {\scriptsize $(0.000003)$} & $0.0643$ {\scriptsize $(0.000001)$} & $0.19\%$ \\ \hline
0.05 & $0.1084$ {\scriptsize $(0.000008)$} & $0.1086$ {\scriptsize $(0.000003)$} & $0.18\%$ \\ \hline
0.1 & $0.2212$ {\scriptsize $(0.000028)$} & $0.2217$ {\scriptsize $(0.000009)$} & $0.24\%$ \\ \hline
0.15 & $0.3344$ {\scriptsize $(0.000059)$} & $0.3349$ {\scriptsize $(0.000018)$} & $0.15\%$ \\ \hline
0.2 & $0.4455$ {\scriptsize $(0.000101)$} & $0.4461$ {\scriptsize $(0.000037)$} & $0.12\%$ \\ \hline
0.25 & $0.5527$ {\scriptsize $(0.000147)$} & $0.5536$ {\scriptsize $(0.000071)$} & $0.15\%$ \\ \hline
\multicolumn{4}{|c|}{$\mu=1.0$, $H=0.5$} \\ \hline
0.03 & $0.0688$ {\scriptsize $(0.000008)$} & $0.0690$ {\scriptsize $(0.000002)$} & $0.30\%$ \\ \hline
0.05 & $0.1163$ {\scriptsize $(0.000017)$} & $0.1165$ {\scriptsize $(0.000004)$} & $0.22\%$ \\ \hline
0.1 & $0.2351$ {\scriptsize $(0.000049)$} & $0.2357$ {\scriptsize $(0.000015)$} & $0.26\%$ \\ \hline
0.15 & $0.3514$ {\scriptsize $(0.000097)$} & $0.3521$ {\scriptsize $(0.000033)$} & $0.19\%$ \\ \hline
0.2 & $0.4630$ {\scriptsize $(0.000154)$} & $0.4638$ {\scriptsize $(0.000063)$} & $0.18\%$ \\ \hline
0.25 & $0.5688$ {\scriptsize $(0.000214)$} & $0.5698$ {\scriptsize $(0.000109)$} & $0.17\%$ \\ \hline
\multicolumn{4}{|c|}{$\mu=1.0$, $H=0.75$} \\ \hline
0.03 & $0.0839$ {\scriptsize $(0.000026)$} & $0.0843$ {\scriptsize $(0.000005)$} & $0.49\%$ \\ \hline
0.05 & $0.1398$ {\scriptsize $(0.000050)$} & $0.1404$ {\scriptsize $(0.000011)$} & $0.44\%$ \\ \hline
0.1 & $0.2722$ {\scriptsize $(0.000126)$} & $0.2732$ {\scriptsize $(0.000033)$} & $0.36\%$ \\ \hline
0.15 & $0.3934$ {\scriptsize $(0.000211)$} & $0.3946$ {\scriptsize $(0.000072)$} & $0.31\%$ \\ \hline
0.2 & $0.5041$ {\scriptsize $(0.000308)$} & $0.5055$ {\scriptsize $(0.000128)$} & $0.28\%$ \\ \hline
0.25 & $0.6053$ {\scriptsize $(0.000401)$} & $0.6065$ {\scriptsize $(0.000202)$} & $0.20\%$ \\ \hline
\multicolumn{4}{|c|}{$\mu=2.0$, $H=0.25$} \\ \hline
0.03 & $0.0689$ {\scriptsize $(0.000008)$} & $0.0691$ {\scriptsize $(0.000002)$} & $0.30\%$ \\ \hline
0.05 & $0.1181$ {\scriptsize $(0.000019)$} & $0.1184$ {\scriptsize $(0.000005)$} & $0.24\%$ \\ \hline
0.1 & $0.2457$ {\scriptsize $(0.000067)$} & $0.2464$ {\scriptsize $(0.000017)$} & $0.26\%$ \\ \hline
0.15 & $0.3738$ {\scriptsize $(0.000143)$} & $0.3746$ {\scriptsize $(0.000047)$} & $0.23\%$ \\ \hline
0.2 & $0.4962$ {\scriptsize $(0.000244)$} & $0.4973$ {\scriptsize $(0.000100)$} & $0.22\%$ \\ \hline
0.25 & $0.6100$ {\scriptsize $(0.000367)$} & $0.6108$ {\scriptsize $(0.000185)$} & $0.15\%$ \\ \hline
\multicolumn{4}{|c|}{$\mu=2.0$, $H=0.5$} \\ \hline
0.03 & $0.0799$ {\scriptsize $(0.000020)$} & $0.0801$ {\scriptsize $(0.000005)$} & $0.29\%$ \\ \hline
0.05 & $0.1366$ {\scriptsize $(0.000045)$} & $0.1371$ {\scriptsize $(0.000011)$} & $0.32\%$ \\ \hline
0.1 & $0.2785$ {\scriptsize $(0.000135)$} & $0.2795$ {\scriptsize $(0.000039)$} & $0.36\%$ \\ \hline
0.15 & $0.4126$ {\scriptsize $(0.000254)$} & $0.4138$ {\scriptsize $(0.000097)$} & $0.28\%$ \\ \hline
0.2 & $0.5336$ {\scriptsize $(0.000383)$} & $0.5360$ {\scriptsize $(0.000188)$} & $0.44\%$ \\ \hline
0.25 & $0.6427$ {\scriptsize $(0.000549)$} & $0.6442$ {\scriptsize $(0.000312)$} & $0.22\%$ \\ \hline
\multicolumn{4}{|c|}{$\mu=2.0$, $H=0.75$} \\ \hline
0.03 & $0.1212$ {\scriptsize $(0.000092)$} & $0.1223$ {\scriptsize $(0.000016)$} & $0.90\%$ \\ \hline
0.05 & $0.2000$ {\scriptsize $(0.000180)$} & $0.2012$ {\scriptsize $(0.000032)$} & $0.58\%$ \\ \hline
0.1 & $0.3710$ {\scriptsize $(0.000406)$} & $0.3735$ {\scriptsize $(0.000128)$} & $0.67\%$ \\ \hline
0.15 & $0.5097$ {\scriptsize $(0.000690)$} & $0.5123$ {\scriptsize $(0.000285)$} & $0.50\%$ \\ \hline
0.2 & $0.6219$ {\scriptsize $(0.000948)$} & $0.6254$ {\scriptsize $(0.000463)$} & $0.55\%$ \\ \hline
0.25 & $0.7139$ {\scriptsize $(0.001233)$} & $0.7181$ {\scriptsize $(0.000701)$} & $0.59\%$ \\ \hline
\multicolumn{4}{|c|}{$\mu=3.0$, $H=0.25$} \\ \hline
0.03 & $0.0741$ {\scriptsize $(0.000013)$} & $0.0745$ {\scriptsize $(0.000004)$} & $0.45\%$ \\ \hline
0.05 & $0.1290$ {\scriptsize $(0.000033)$} & $0.1294$ {\scriptsize $(0.000007)$} & $0.29\%$ \\ \hline
0.1 & $0.2739$ {\scriptsize $(0.000124)$} & $0.2748$ {\scriptsize $(0.000032)$} & $0.35\%$ \\ \hline
0.15 & $0.4180$ {\scriptsize $(0.000252)$} & $0.4193$ {\scriptsize $(0.000092)$} & $0.30\%$ \\ \hline
0.2 & $0.5513$ {\scriptsize $(0.000442)$} & $0.5529$ {\scriptsize $(0.000202)$} & $0.27\%$ \\ \hline
0.25 & $0.6687$ {\scriptsize $(0.000678)$} & $0.6701$ {\scriptsize $(0.000371)$} & $0.20\%$ \\ \hline
\multicolumn{4}{|c|}{$\mu=3.0$, $H=0.5$} \\ \hline
0.03 & $0.0934$ {\scriptsize $(0.000039)$} & $0.0938$ {\scriptsize $(0.000009)$} & $0.41\%$ \\ \hline
0.05 & $0.1617$ {\scriptsize $(0.000088)$} & $0.1623$ {\scriptsize $(0.000019)$} & $0.34\%$ \\ \hline
0.1 & $0.3300$ {\scriptsize $(0.000269)$} & $0.3317$ {\scriptsize $(0.000085)$} & $0.50\%$ \\ \hline
0.15 & $0.4817$ {\scriptsize $(0.000505)$} & $0.4837$ {\scriptsize $(0.000222)$} & $0.41\%$ \\ \hline
0.2 & $0.6089$ {\scriptsize $(0.000838)$} & $0.6130$ {\scriptsize $(0.000415)$} & $0.67\%$ \\ \hline
0.25 & $0.7162$ {\scriptsize $(0.001144)$} & $0.7188$ {\scriptsize $(0.000687)$} & $0.37\%$ \\ \hline
\multicolumn{4}{|c|}{$\mu=3.0$, $H=0.75$} \\ \hline
0.03 & $0.1756$ {\scriptsize $(0.000237)$} & $0.1776$ {\scriptsize $(0.000041)$} & $1.14\%$ \\ \hline
0.05 & $0.2832$ {\scriptsize $(0.000447)$} & $0.2858$ {\scriptsize $(0.000094)$} & $0.93\%$ \\ \hline
0.1 & $0.4907$ {\scriptsize $(0.001077)$} & $0.4974$ {\scriptsize $(0.000470)$} & $1.38\%$ \\ \hline
0.15 & $0.6334$ {\scriptsize $(0.001794)$} & $0.6457$ {\scriptsize $(0.001156)$} & $1.94\%$ \\ \hline
0.2 & $0.7348$ {\scriptsize $(0.002296)$} & $0.7507$ {\scriptsize $(0.001391)$} & $2.17\%$ \\ \hline
0.25 & $0.8086$ {\scriptsize $(0.003083)$} & $0.8290$ {\scriptsize $(0.002117)$} & $2.52\%$ \\ \hline
 
\end{longtable}
}

{\small
\begin{longtable}{|l|l|l|l|}
\caption{Threshold stopping rules.
``Rel.\ loss'' is the relative loss $(\underline{P}^N - P_{x^*})/\underline{P}^N$.}
\label{t:threshold}\\
\hline
$h$ & $x^*$ & $P_{x^*}$ & rel.\ loss \\ \hline
\multicolumn{4}{|c|}{$\mu=1.0$, $H=0.25$} \\ \hline
0.03 & $1.1172$ & $0.0640$ {\scriptsize $(0.000004)$} & $0.33\%$ \\ \hline
0.05 & $1.1459$ & $0.1080$ {\scriptsize $(0.000009)$} & $0.43\%$ \\ \hline
0.1 & $1.1990$ & $0.2202$ {\scriptsize $(0.000030)$} & $0.46\%$ \\ \hline
0.15 & $1.2315$ & $0.3330$ {\scriptsize $(0.000062)$} & $0.42\%$ \\ \hline
0.2 & $1.2498$ & $0.4439$ {\scriptsize $(0.000103)$} & $0.37\%$ \\ \hline
0.25 & $1.2545$ & $0.5515$ {\scriptsize $(0.000153)$} & $0.23\%$ \\ \hline
\multicolumn{4}{|c|}{$\mu=1.0$, $H=0.5$} \\ \hline
0.03 & $1.2494$ & $0.0683$ {\scriptsize $(0.000009)$} & $0.69\%$ \\ \hline
0.05 & $1.2822$ & $0.1153$ {\scriptsize $(0.000019)$} & $0.82\%$ \\ \hline
0.1 & $1.3293$ & $0.2334$ {\scriptsize $(0.000052)$} & $0.72\%$ \\ \hline
0.15 & $1.3574$ & $0.3492$ {\scriptsize $(0.000101)$} & $0.64\%$ \\ \hline
0.2 & $1.3616$ & $0.4607$ {\scriptsize $(0.000156)$} & $0.51\%$ \\ \hline
0.25 & $1.3516$ & $0.5668$ {\scriptsize $(0.000219)$} & $0.35\%$ \\ \hline
\multicolumn{4}{|c|}{$\mu=1.0$, $H=0.75$} \\ \hline
0.03 & $1.6665$ & $0.0824$ {\scriptsize $(0.000029)$} & $1.72\%$ \\ \hline
0.05 & $1.6952$ & $0.1373$ {\scriptsize $(0.000053)$} & $1.73\%$ \\ \hline
0.1 & $1.7082$ & $0.2682$ {\scriptsize $(0.000126)$} & $1.46\%$ \\ \hline
0.15 & $1.6739$ & $0.3886$ {\scriptsize $(0.000206)$} & $1.24\%$ \\ \hline
0.2 & $1.6425$ & $0.4988$ {\scriptsize $(0.000295)$} & $1.04\%$ \\ \hline
0.25 & $1.5640$ & $0.6000$ {\scriptsize $(0.000375)$} & $0.88\%$ \\ \hline
\multicolumn{4}{|c|}{$\mu=2.0$, $H=0.25$} \\ \hline
0.03 & $1.2493$ & $0.0684$ {\scriptsize $(0.000009)$} & $0.69\%$ \\ \hline
0.05 & $1.3121$ & $0.1170$ {\scriptsize $(0.000021)$} & $0.89\%$ \\ \hline
0.1 & $1.4363$ & $0.2435$ {\scriptsize $(0.000072)$} & $0.90\%$ \\ \hline
0.15 & $1.5093$ & $0.3707$ {\scriptsize $(0.000146)$} & $0.82\%$ \\ \hline
0.2 & $1.5547$ & $0.4929$ {\scriptsize $(0.000244)$} & $0.67\%$ \\ \hline
0.25 & $1.5972$ & $0.6069$ {\scriptsize $(0.000370)$} & $0.50\%$ \\ \hline
\multicolumn{4}{|c|}{$\mu=2.0$, $H=0.5$} \\ \hline
0.03 & $1.5493$ & $0.0786$ {\scriptsize $(0.000023)$} & $1.59\%$ \\ \hline
0.05 & $1.6395$ & $0.1344$ {\scriptsize $(0.000049)$} & $1.63\%$ \\ \hline
0.1 & $1.7597$ & $0.2744$ {\scriptsize $(0.000137)$} & $1.45\%$ \\ \hline
0.15 & $1.7983$ & $0.4073$ {\scriptsize $(0.000250)$} & $1.28\%$ \\ \hline
0.2 & $1.8501$ & $0.5289$ {\scriptsize $(0.000397)$} & $0.87\%$ \\ \hline
0.25 & $1.8192$ & $0.6380$ {\scriptsize $(0.000544)$} & $0.73\%$ \\ \hline
\multicolumn{4}{|c|}{$\mu=2.0$, $H=0.75$} \\ \hline
0.03 & $2.6586$ & $0.1172$ {\scriptsize $(0.000092)$} & $3.27\%$ \\ \hline
0.05 & $2.7469$ & $0.1934$ {\scriptsize $(0.000170)$} & $3.34\%$ \\ \hline
0.1 & $2.7861$ & $0.3604$ {\scriptsize $(0.000386)$} & $2.86\%$ \\ \hline
0.15 & $2.8021$ & $0.4972$ {\scriptsize $(0.000635)$} & $2.46\%$ \\ \hline
0.2 & $2.6111$ & $0.6093$ {\scriptsize $(0.000834)$} & $2.04\%$ \\ \hline
0.25 & $2.4753$ & $0.7027$ {\scriptsize $(0.001062)$} & $1.57\%$ \\ \hline
\multicolumn{4}{|c|}{$\mu=3.0$, $H=0.25$} \\ \hline
0.03 & $1.3972$ & $0.0733$ {\scriptsize $(0.000016)$} & $1.05\%$ \\ \hline
0.05 & $1.5037$ & $0.1273$ {\scriptsize $(0.000037)$} & $1.32\%$ \\ \hline
0.1 & $1.7192$ & $0.2703$ {\scriptsize $(0.000128)$} & $1.30\%$ \\ \hline
0.15 & $1.8643$ & $0.4131$ {\scriptsize $(0.000268)$} & $1.17\%$ \\ \hline
0.2 & $2.0032$ & $0.5459$ {\scriptsize $(0.000461)$} & $0.98\%$ \\ \hline
0.25 & $2.0231$ & $0.6639$ {\scriptsize $(0.000664)$} & $0.72\%$ \\ \hline
\multicolumn{4}{|c|}{$\mu=3.0$, $H=0.5$} \\ \hline
0.03 & $1.9027$ & $0.0912$ {\scriptsize $(0.000042)$} & $2.36\%$ \\ \hline
0.05 & $2.0649$ & $0.1578$ {\scriptsize $(0.000091)$} & $2.43\%$ \\ \hline
0.1 & $2.2761$ & $0.3232$ {\scriptsize $(0.000258)$} & $2.07\%$ \\ \hline
0.15 & $2.4622$ & $0.4732$ {\scriptsize $(0.000503)$} & $1.76\%$ \\ \hline
0.2 & $2.4267$ & $0.6014$ {\scriptsize $(0.000739)$} & $1.23\%$ \\ \hline
0.25 & $2.4881$ & $0.7089$ {\scriptsize $(0.001048)$} & $1.01\%$ \\ \hline
\multicolumn{4}{|c|}{$\mu=3.0$, $H=0.75$} \\ \hline
0.03 & $4.2068$ & $0.1675$ {\scriptsize $(0.000232)$} & $4.62\%$ \\ \hline
0.05 & $4.4001$ & $0.2704$ {\scriptsize $(0.000415)$} & $4.50\%$ \\ \hline
0.1 & $4.6102$ & $0.4721$ {\scriptsize $(0.000913)$} & $3.79\%$ \\ \hline
0.15 & $4.3036$ & $0.6154$ {\scriptsize $(0.001414)$} & $2.85\%$ \\ \hline
0.2 & $4.0037$ & $0.7169$ {\scriptsize $(0.001807)$} & $2.43\%$ \\ \hline
0.25 & $3.9344$ & $0.7943$ {\scriptsize $(0.002434)$} & $1.76\%$ \\ \hline
 
\end{longtable}
}

\section{Appendix}

This appendix is devoted to the proof of Proposition \ref{p:error}.
First we need an auxiliary estimate for stochastic exponentials.
Let $Y$ denote a standard Brownian motion under the measure $\Pt$.
For a deterministic function $\psi\in L^2([0,1])$, put
\[
\mathcal E_t(\psi) = \exp\left(\int_0^t \psi(u) dY_u - \frac12\int_0^t\psi^2(u) du\right), \qquad t\in[0,1].
\]
\begin{lemma}
\label{l:exp-bound}
If deterministic functions $\psi,\phi$ satisfy
\[
\int_0^1\psi^2du \le \sigma_*^2,\qquad \int_0^1\phi^2du \le \sigma_*^2,
\]
then for any $t\le1$
\begin{equation}
\label{exp-compare}
\Et|\mathcal E_t(\psi)-\mathcal E_t(\phi)| \le e^{\frac{\sigma_*^2}2}(1+\sigma_*) \left(\int_0^t(\psi(u)-\phi(u))^2 du\right)^{\frac12}.
\end{equation}
\end{lemma}

\begin{proof}
By the inequality $|e^x-e^y|\le\frac12(e^x+e^y)|x-y|$ and the Cauchy--Schwarz inequality,
\[
\Et|\mathcal E_t(\psi)-\mathcal E_t(\phi)| \le \frac12\Bigl(\|\mathcal E_t(\psi)\|_{L^2} + \|\mathcal E_t(\phi)\|_{L^2}\Bigr)
\bigl\|\log\mathcal E_t(\psi) - \log\mathcal E_t(\phi)\bigr\|_{L^2},
\]
where $\|\mathcal E_t(\psi)\|_{L^2},\,\|\mathcal E_t(\phi)\|_{L^2}\le e^{\sigma_*^2/2}$, and, by the It\^o isometry,
\begin{multline*}
\bigl\|\log\mathcal E_t(\psi)-\log\mathcal E_t(\phi)\bigr\|_{L^2} \le \Bigl(\int_0^t(\psi-\phi)^2du\Bigr)^{\frac12} + \frac12\Bigl|\int_0^t(\psi^2-\phi^2) du\Bigr| \\\le
(1+\sigma_*)\Bigl(\int_0^t(\psi-\phi)^2du\Bigr)^{\frac12},
\end{multline*}
since $|\int_0^t(\psi^2-\phi^2)du|\le\|\psi-\phi\|_{L^2}\|\psi+\phi\|_{L^2} \le 2\sigma_*\|\psi-\phi\|_{L^2}$.
\end{proof}

\begin{proof}[\normalfont\textbf{Proof of Proposition \ref{p:error}}]
Without loss of generality, assume $T=1$.
We will write $k(s)=\lfloor s/\Delta t\rfloor$.
By $c$ we denote a positive constant which does not depend on $N$, $s$, $u$ (but depends on $H$, $T$, $\mu$) and may change from line to line.

For $s\in[0,1)$, $u\in[0,1]$ define the functions
\[
\psi_s(u) = \mu(u,s)\I(u>s),\qquad \bar\psi_s(u) = \sum_{m=k(s)+1}^N \mu(t_m,t_{k(s)}) \I(t_{m-1}<u\le t_m).
\]
Then $L^s_t = \mathcal E_t(\psi_s)$ for all $t\in[0,1]$, and $e^{R^{k(s)}_n} = \mathcal E_{t_n}(\bar\psi_s)$ for all $n>k(s)$.
By Lemma~\ref{l:mu-bound}, $\int_0^1\psi_s^2(u)du\le \frac{c^2}{2-2H}$ and
\[
\int_0^1\bar\psi_s^2(u)du = \Delta t\sum_{m=k(s)+1}^N\mu^2(t_m,t_{k(s)}) \le c^2\Delta t^{2-2H}\sum_{j=1}^{N}j^{1-2H} \le c',
\]
where we used that $\sum_{j=1}^{J}j^{1-2H}\le cJ^{2-2H}$ for all $J\ge1$.
Hence there exists a constant $\sigma_*$ such that
\begin{equation}
\label{var-bound}
\int_0^1\psi_s^2(u)du\le\sigma_*^2,\qquad \int_0^1\bar\psi_s^2(u)du\le\sigma_*^2 \qquad\text{for all}\ s\in[0,1)\ \text{and all}\ N,
\end{equation}
which allows us to apply Lemma \ref{l:exp-bound}.

\emph{Step 1.}
Let $\tau^*$ be an optimal stopping time in problem \eqref{V-A}, which exists by Theorem~\ref{main-theorem}, and let $\tau = \lceil\tau^*/\Delta t\rceil\Delta t$,
so that $\tau/\Delta t\in\S^N$ and $\tau-\Delta t<\tau^*\le\tau$.
Let us show that
\begin{equation}
\label{discr-1-gen}
\Et A_{\tau^*} - \Et A_\tau \le c_1\sqrt{\Delta t}.
\end{equation}
By Fubini's theorem,
\[
\Et A_{\tau^*} - \Et A_\tau = \frac1h\int_0^1\Et\Bigl[(\I(\tau^*-h\le s\le\tau^*)-\I(\tau-h\le s\le\tau)) L^s_{\tau^*}\Bigr]ds,
\]
where in the second term we replaced $L^s_\tau$ by $L^s_{\tau^*}$, using that the random variable $\I(\tau-h\le s\le\tau)$ is $\F^X_{\tau^*}$-measurable (as $\tau$ is a function of $\tau^*$) and $\Et(L^s_\tau\mid\F^X_{\tau^*}) = L^s_{\tau^*}$ by the optional sampling theorem applied to the uniformly integrable martingale $L^s$.
Since $\tau-h\le\tau^*\le\tau$, the difference of the indicators equals $\I(\tau^*-h\le s<\tau-h)-\I(\tau^*<s\le\tau)$, and on the event $\{s>\tau^*\}$ we have $L^s_{\tau^*}=1$, so the contribution of the second indicator is non-positive.
Therefore, by the Cauchy--Schwarz inequality and the inclusion $\{\tau^*-h\le s<\tau-h\}\subseteq \{s+h-\Delta t<\tau^*\le s+h\}$ (which holds because $\tau\le\tau^*+\Delta t$),
\[
\Et A_{\tau^*}-\Et A_\tau \le \frac1h\int_0^1(\Et(L^s_{\tau^*})^2)^{\frac12} (\Pt(s+h-\Delta t<\tau^*\le s+h))^{\frac12}ds.
\]
Since $(L^s_t)^2 = \exp(\int_0^t\psi_s^2du) \mathcal E_t(2\psi_s)$ and $\Et \mathcal E_{\tau^*}(2\psi_s)=1$ by the optional sampling theorem, we have $\Et(L^s_{\tau^*})^2\le e^{\sigma_*^2}$.
Applying the Cauchy--Schwarz inequality to the integral with respect to $s$ and Fubini's theorem, we find
\[
\int_0^1(\Pt(s+h-\Delta t<\tau^*\le s+h))^{\frac12}ds \le \left(\int_0^1\Pt(s+h-\Delta t<\tau^*\le s+h)ds\right)^{\frac12} \le\sqrt{\Delta t},
\]
which yields \eqref{discr-1-gen} with $c_1 = \frac1h e^{\sigma_*^2/2}$.

\emph{Step 2.}
Let us show that for all $s\in[0,1-h)$ and all $N$
\begin{equation}
\label{kernel-bound}
\int_0^{1-h} (\psi_s(u)-\bar\psi_s(u))^2du \le c_2 \Delta t^{2-2H}.
\end{equation}
Fix $s$ and put $k=k(s)$, so that $t_k\le s<t_{k+1}$; both functions vanish on $[0,t_k]$.
On the interval $(t_k,t_{k+3}\wedge(1-h)]$, Lemma~\ref{l:mu-bound} gives
\[
|\psi_s(u)|\le c (u-s)^{\frac12-H}\I(u>s), \qquad |\bar\psi_s(u)|\le c\max_{1\le j\le 3}(j\Delta t)^{\frac12-H}\le c'\Delta t^{\frac12-H},
\]
whence
\[
\int_{t_k}^{t_{k+3}\wedge(1-h)}(\psi_s-\bar\psi_s)^2du \le
2c^2\int_s^{s+3\Delta t}(u-s)^{1-2H}du + 2c'^2\Delta t^{1-2H}\cdot3\Delta t \le
c''\Delta t^{2-2H}.
\]
Consider the remaining part $u\in(t_{k+3},1-h]$ (if non-empty), on which $u-s>2\Delta t$.
For $u\in(t_{m-1},t_m]$ with $m\ge k+4$, we estimate
\begin{equation}
\label{kernel-triangle}
|\psi_s(u)-\bar\psi_s(u)| \le |\mu(u,s)-\mu(u,t_k)| + |\mu(u,t_k)-\mu(t_m,t_k)|.
\end{equation}
For the second term in \eqref{kernel-triangle}, by \eqref{mu-du} (or using the explicit formula \eqref{mu-u-0} for $\mu(u,0)$ when $t_k=0$),
\[
|\mu(u,t_k)-\mu(t_m,t_k)| \le \Delta t\sup_{v\in[t_{m-1},t_m]}|\partial_v\mu(v,t_k)| \le c\Delta t(t_{m-1}-t_k)^{-\frac12-H},
\]
so its contribution to the integral over $(t_{k+3},1-h]$ in \eqref{kernel-bound} does not exceed
\[
\sum_{m\ge k+4}\int_{t_{m-1}}^{t_m} c^2\Delta t^2(t_{m-1}-t_k)^{-1-2H}du
= c^2\Delta t^{2-2H}\sum_{j\ge3}j^{-1-2H}
\le c'\Delta t^{2-2H}.
\]
For the first term in \eqref{kernel-triangle}, by \eqref{mu-ds},
\[
|\mu(u,s)-\mu(u,t_k)| \le \int_{t_k}^s|\partial_r\mu(u,r)| dr
\le c \Delta t (u-s)^{-\frac12-H} + \frac cu\int_{t_k}^s r^{\frac12-H}dr.
\]
The contribution of the first summand to this integral is estimated, using $u-s>2\Delta t$, by
\[
\int_{t_{k+3}}^{1-h}c^2\Delta t^2(u-s)^{-1-2H}du
\le c^2\Delta t^2\int_{2\Delta t}^{\infty}v^{-1-2H}dv
= \frac{c^2}{2H\cdot4^H} \Delta t^{2-2H}.
\]
For the second summand, observe that $[t_k,s]\subseteq[(s-\Delta t)^+,s]$ and
\[
\int_{(s-\Delta t)^+}^s r^{\frac12-H}dr \le c\Delta t (s\vee\Delta t)^{\frac12-H}.
\]
Indeed, if $H\le\frac12$, the integrand is non-decreasing and the integral does not exceed $\Delta t s^{\frac12-H}\le\Delta t (s\vee\Delta t)^{\frac12-H}$;
if $H>\frac12$ and $s\ge2\Delta t$, it does not exceed $\Delta t (s-\Delta t)^{\frac12-H}\le\sqrt2 \,\Delta ts^{\frac12-H}$;
finally, if $H>\frac12$ and $s<2\Delta t$, it does not exceed $\int_0^{2\Delta t}r^{\frac12-H}dr\le c\Delta t^{\frac32-H} \le c'\Delta t(s\vee\Delta t)^{\frac12-H}$.
Since $u>t_{k+3} > s\vee\Delta t$, the contribution of the second summand to the integral does not exceed
\begin{multline*}
\int_{t_{k+3}}^{1-h}\frac{c^2\Delta t^2(s\vee\Delta t)^{1-2H}}{u^2} du
\le c^2\Delta t^2(s\vee\Delta t)^{1-2H}\int_{s\vee\Delta t}^{\infty}\frac{du}{u^2}\\
= c^2\Delta t^2(s\vee\Delta t)^{-2H}
\le c^2\Delta t^{2-2H}.
\end{multline*}
Combining the above estimates (and using $(a+b+c)^2\le3(a^2+b^2+c^2)$), we obtain \eqref{kernel-bound}.

\emph{Step 3.}
Let us show that for any stopping time $\nu\in\S^N$
\begin{equation}
\label{discr-2-gen}
\Et|A_{t_\nu}-A^N_\nu| \le c_3\Delta t^{1-H}.
\end{equation}
For $n\in\mathbb T^N$ we can write
\[
A_{t_n}-A^N_n = \frac1h\int_{t_n-h}^{t_n}U_n(s) ds,\qquad U_n(s) := \mathcal E_{t_n}(\psi_s)-\mathcal E_{t_n}(\bar\psi_s),
\]
since $A_{t_n} = \frac1h\int_{t_n-h}^{t_n}\mathcal E_{t_n}(\psi_s)ds$ and $A^N_n = \frac1d\sum_{k=n-d}^{n-1}e^{R^k_n} = \frac1h\int_{t_n-h}^{t_n}\mathcal E_{t_n}(\bar\psi_s)ds$ (recall that $\bar\psi_s$ depends on $s$ only through $k(s)$, and $k(s)=k$ for $s\in[t_k,t_{k+1})$).
For each fixed $s$, the sequence $(U_n(s))_{0\le n\le N}$ is a $\Pt$-martingale with respect to $(\F^X_{t_n})_{n=0}^N$, being the difference of two martingales;
hence $(|U_n(s)|)_{0\le n\le N}$ is a submartingale, and by the optional sampling theorem $\Et|U_\nu(s)|\le\Et|U_{N-d}(s)|$ for any $\nu\in\S^N$.
Consequently, by Fubini's theorem,
\[
\Et|A_{t_\nu}-A^N_\nu|
\le \frac1h\Et\int_0^{1-h}\I(t_\nu-h\le s<t_\nu)|U_\nu(s)|ds
\le \frac1h\int_0^{1-h}\Et|U_{N-d}(s)|ds.
\]
By the comparison estimate \eqref{exp-compare} applied with $t = t_{N-d} = 1-h$, together with \eqref{var-bound} and \eqref{kernel-bound},
\[
\Et|U_{N-d}(s)| = \Et\bigl|\mathcal E_{1-h}(\psi_s)-\mathcal E_{1-h}(\bar\psi_s)\bigr| \le e^{\frac{\sigma_*^2}{2}}(1+\sigma_*)\sqrt{c_2} \Delta t^{1-H}
\]
for all $s\in[0,1-h)$, which proves \eqref{discr-2-gen}.

\emph{Step 4.}
Let $\nu^*$ be an optimal stopping time in problem \eqref{discrete}, and let $\tau^*$, $\tau$ be as in Step~1.
Since $t_{\nu^*}$ is a stopping time in $\S^h$ and $\tau/\Delta t\in\S^N$, estimates \eqref{discr-1-gen} and \eqref{discr-2-gen} imply
\[
V \ge \Et A_{t_{\nu^*}} \ge \Et A^N_{\nu^*} - c_3\Delta t^{1-H} = V^N - c_3\Delta t^{1-H}
\]
and
\begin{multline*}
V^N \ge \Et A^N_{\tau/\Delta t} \ge \Et A_\tau - c_3\Delta t^{1-H} \\
\ge \Et A_{\tau^*} - c_1\sqrt{\Delta t} - c_3\Delta t^{1-H} 
= V - c_1\sqrt{\Delta t} - c_3\Delta t^{1-H},
\end{multline*}
which proves the proposition.
\end{proof}

\medskip
\noindent
\textbf{Supplementary material.}
The code for the numerical experiments in the paper can be found at \url{https://github.com/mzhitlukhin/fbm-changepoint}.

\medskip
\noindent
\textbf{Use of generative AI.}
The proof of Proposition \ref{p:error} in the case $H\neq1/2$ and the continuity of the process $A_t$ in the proof of Theorem \ref{main-theorem}, including the necessary bounds from Lemma \ref{l:mu-derivatives}, were obtained with the assistance of generative AI (Claude Fable by Anthropic). We also used the same genAI system to assist in writing code for the numerical experiments and to improve the use of the English language in the paper.
We carefully verified the output produced by AI; any remaining errors are our own.

\phantomsection
\addcontentsline{toc}{section}{References}
\printbibliography

@article{Shiryaev63-en,
  title={On optimum methods in quickest detection problems},
  author={Shiryaev, Albert Nikolaevich},
  journal={Theory of Probability and Its Applications},
  volume={8},
  number={1},
  pages={22--46},
  year={1963},
  langid={english}
}

@Book(Shiryaev17-en,
author      = {Shiryaev, Albert Nikolaevich},
title       = {Stochastic Disorder Problems},
publisher   = {Springer},
year        = 2019,
langid = {english}
)

@book(PoorHadjiliadis08,
author      = {Poor, H. Vincent and Hadjiliadis, Olympia},
title       = {Quickest Detection},
publisher   = {Cambridge University Press},
year        = 2008,
langid = {english}
)

@book(PeskirShiryaev06,
author      = {Peskir, Goran and Shiryaev, Albert},
title       = {Optimal Stopping and Free-Boundary Problems},
publisher   = {Springer},
year        = 2006,
langid = {english}
)

@article{ZhitlukhinShiryaev12-en,
  author = {Zhitlukhin, Mikhail Valentinovich and Shiryaev, Albert Nikolaevich},
  journal = {Theory of Probability and Its Applications},
  title = {Bayesian disorder problems on filtered probability spaces},
  year = {2013},
  volume=57,
  number=3,
  pages={497--511},
  langid = {english}
}

@article{Shiryaev61-en,
  author = {Shiryaev, Albert Nikolaevich},
  journal = {Doklady Akademii Nauk SSSR},
  title = {The problem of quickest detection of a violation of stationary behavior},
  volume = {138},
  pages = {1039--1042},
  year = {1961},
  note = {In Russian},
  langid = {english}
}

@article{NorrosValkeilaVirtamo99,
author = {Ilkka Norros and Esko Valkeila and Jorma Virtamo},
title = {An elementary approach to a {G}irsanov formula and other analytical results on fractional {B}rownian motions},
volume = {5},
journal = {Bernoulli},
number = {4},
publisher = {Bernoulli Society for Mathematical Statistics and Probability},
pages = {571 -- 587},
year = {1999},
langid = {english}
}

@article{ZhitlukhinMuravlev+16,
  title={On confidence intervals for {B}rownian motion changepoint times},
  author={Zhitlukhin, Mikhail Valentinovich and Muravlev, Alexey Anatol'evich and Shiryaev, Albert Nikolaevich},
  journal={Russian Mathematical Surveys},
  volume={71},
  number={1},
  pages={159--160},
  year={2016},
  publisher={IOP Publishing},
langid = {english}
}

@article{HaughKogan04,
  title={Pricing {A}merican options: A duality approach},
  author={Haugh, Martin B and Kogan, Leonid},
  journal={Operations Research},
  volume={52},
  number={2},
  pages={258--270},
  year={2004},
  langid = {english}
}

@article{Rogers02,
  title={Monte {C}arlo valuation of {A}merican options},
  author={Rogers, Leonard C G},
  journal={Mathematical Finance},
  volume={12},
  number={3},
  pages={271--286},
  year={2002},
  publisher={Wiley Online Library},
  langid = {english}
}

@article{ChronopoulouFellouris13,
  title={Optimal sequential change detection for fractional diffusion-type processes},
  author={Chronopoulou, Alexandra and Fellouris, Georgios},
  journal={Journal of Applied Probability},
  volume={50},
  number={1},
  pages={29--41},
  year={2013},
  publisher={Cambridge University Press},
  langid = {english}
}

@article{GapeevStoyev17,
  title={On the sequential testing and quickest change-point detection problems for Gaussian processes},
  author={Gapeev, Pavel V and Stoev, Yavor I},
  journal={Stochastics},
  volume={89},
  number={8},
  pages={1143--1165},
  year={2017},
  publisher={Taylor \& Francis},
  langid = {english}
}

@article{Kucharczyk18,
  title={Variance change point detection for fractional Brownian motion based on the likelihood ratio test},
  author={Kucharczyk, Daniel and Wy{\l}oma{\'n}ska, Agnieszka and Sikora, Grzegorz},
  journal={Physica A},
  volume={490},
  pages={439--450},
  year={2018},
  publisher={Elsevier},
  langid = {english}  
}

@article{MishraRao14,
  title={Estimation of change point for switching fractional diffusion processes},
  author={Mishra, MN and Prakasa Rao, BLS},
  journal={Stochastics},
  volume={86},
  number={3},
  pages={429--449},
  year={2014},
  publisher={Taylor \& Francis},
  langid = {english}    
}

@article{Kuan98,
  title={Change-point estimation of fractionally integrated processes},
  author={Kuan, Chung-Ming and Hsu, Chih-Chiang},
  journal={Journal of Time Series Analysis},
  volume={19},
  number={6},
  pages={693--708},
  year={1998},
  publisher={Wiley Online Library},
  langid = {english}    
}

@article{Bibinger20,
title = {Cusum tests for changes in the {H}urst exponent and volatility of fractional {B}rownian motion},
author = {Markus Bibinger},
journal = {Statistics \& Probability Letters},
volume = {161},
pages = {108725},
year = {2020},
langid = {english}    
}

@book{TartakovskyNikiforov+14,
  title={Sequential Analysis: Hypothesis Testing and Changepoint Detection},
  author={Tartakovsky, Alexander and Nikiforov, Igor and Basseville, Michele},
  year={2014},
  publisher={CRC press},
langid = {english}    
}

@article(MandelbrotVanNess68,
author      = {Mandelbrot, Benoit B and {van Ness}, John W},
title       = {Fractional {B}rownian motions, fractional noises and
              applications},
journal     = {SIAM Review},
year        = 1968,
volume      = 10,
number      = 4,
pages       = {422--437},
langid = {english}    
)

@article(Jost06,
author      = {Jost, C{\'e}line},
title       = {Transformation formulas for fractional {B}rownian motion},
journal     = {Stochastic Processes and Their Applications},
year        = 2006,
volume      = 116,
number      = 10,
pages       = {1341--1357},
langid = {english}    
)

@article{BeckerCheridito+19,
  title={Deep optimal stopping},
  author={Becker, Sebastian and Cheridito, Patrick and Jentzen, Arnulf},
  journal={Journal of Machine Learning Research},
  volume={20},
  number={74},
  pages={1--25},
  year={2019},
langid = {english}    
}

@article{Willinger+95,
  title={Self-similarity in high-speed packet traffic: analysis and modeling of Ethernet traffic measurements},
  author={Willinger, Walter and Taqqu, Murad S and Leland, Will E and Wilson, Daniel V},
  journal={Statistical science},
  pages={67--85},
  year={1995},
  publisher={JSTOR}
}

@article{Hurst51,
  title={Long-term storage capacity of reservoirs},
  author={Hurst, Harold Edwin},
  journal={Transactions of the American Society of Civil Engineers},
  volume={116},
  number={1},
  pages={770--799},
  year={1951},
  publisher={American Society of Civil Engineers}
}

@book{Beran94,
  title={Statistics for Long-Memory Processes},
  author={Beran, Jan},
  year={2017},
  publisher={Routledge}
}

@book{SofronovSzajowski24,
  title={Multiple stopping problems: Unilateral and multilateral approaches},
  author={Sofronov, Georgy and Szajowski, Krzysztof},
  year={2024},
  publisher={Chapman and Hall/CRC}
}

@article{BojdeckiHosza84,
  title={On a generalized disorder problem},
  author={Bojdecki, Tomasz and Hosza, Jerzy},
  journal={Stochastic Processes and Their Applications},
  volume={18},
  number={2},
  pages={349--359},
  year={1984},
  publisher={Elsevier}
}

@article{RobbinsMonro51,
  title={A stochastic approximation method},
  author={Robbins, Herbert and Monro, Sutton},
  journal={The Annals of Mathematical Statistics},
  volume={22},
  number={3},
  pages={400--407},
  year={1951},
  langid = {english}
}

@misc{KingmaBa15,
  title={{A}dam: {A} method for stochastic optimization},
  author={Kingma, Diederik P. and Ba, Jimmy},
  howpublished = {arXiv:1412.6980},
  year={2014},
  langid = {english}
}

\end{document}